\documentclass[11pt,a4paper]{article}

\usepackage{graphicx,latexsym,euscript,makeidx,color,bm}
\usepackage{amsmath,amsfonts,amssymb,amsthm,thmtools,mathtools,mathrsfs,enumerate}
\usepackage[colorlinks,linkcolor=blue,anchorcolor=green,citecolor=red,hypertexnames=false]{hyperref}

\usepackage{tikz}
\usetikzlibrary{fit,calc,positioning}
\tikzstyle{Block}=[rectangle,minimum width=3cm,minimum height=1cm,text centered,text width=5.2cm,draw=black]
\tikzstyle{Implication}=[rectangle,minimum width=3cm,minimum height=1cm,text centered,text width=5.2cm]
\tikzstyle{jian}=[<->, >=stealth]

\usepackage{geometry}
\allowdisplaybreaks[4]

\def\dbA{\mathbb{A}}      \def\hA{\widehat{A}} 
\def\dbB{\mathbb{B}}      \def\hB{\widehat{B}} 
\def\dbC{\mathbb{C}}      \def\hC{\widehat{C}} 
\def\dbD{\mathbb{D}}  \def\cD{{\cal D}}    
\def\dbE{\mathbb{E}} \def\sE{\mathscr{E}}   
\def\dbF{\mathbb{F}} \def\sF{\mathscr{F}} \def\cF{{\cal F}}  
    
 \def\sH{\mathscr{H}}   
    
  \def\cJ{{\cal J}}  
  \def\cK{{\cal K}}  
  \def\cL{{\cal L}}  
  \def\cM{{\cal M}}   
\def\dbN{\mathbb{N}}    
    
\def\dbP{\mathbb{P}}    
    
\def\dbR{\mathbb{R}}  \def\cR{{\cal R}}  
\def\dbS{\mathbb{S}}  \def\cS{{\cal S}}  
    
  \def\cU{{\cal U}}  
  \def\cV{{\cal V}}  
  \def\cW{{\cal W}}

\def\hb{\hbox}
\def\ms{\medskip}

\def\ae{\hb{a.e.}}
        \def\lan{\langle}    \def\as{\hb{a.s.}}
   \def\ran{\rangle}    \def\tr{\hb{tr$\,$}}
         \def\rank{\hb{rank\,}}
\def\no{\noindent}

     \def\({\Big (}       \def\ba{\begin{aligned}}
      \def\){\Big )}       \def\ea{\end{aligned}}
      \def\[{\Big[}        \def\bel{\begin{equation}\label}
          \def\]{\Big]}        \def\ee{\end{equation}}
\def\wt{\widetilde}

  \def\G{\Gamma}      \def\Om{\Omega}  
   \def\D{\Delta}

\def\bp{\begin{pmatrix}}
\def\ep{\end{pmatrix}}

                 \def\hb{\hbox}
\def\ms{\medskip}              \def\ae{\text{a.e.}}
          \def\lan{\langle}       \def\as{\text{a.s.}}
         \def\ran{\rangle}       \def\tr{\hb{tr$\,$}}
             
\def\no{\noindent}

  \def\({\Big(}           
       \def\){\Big)}           
\def\wt{\widetilde}   \def\[{\Big[}           
\def\wh{\widehat}     \def\]{\Big]}

\DeclareMathOperator{\im}{im}
\DeclareMathOperator{\diag}{diag}

\DeclareMathOperator{\Span}{span}

\newtheoremstyle{thry}
{}      
{}      
{\sl}   
{}      
{\bf}   
{.}     
{.5em}  
{}      

\theoremstyle{thry}

\newtheorem{theorem}{Theorem}[section]
\newtheorem{proposition}[theorem]{Proposition}

\newtheorem{lemma}[theorem]{Lemma}

\theoremstyle{definition}
\newtheorem{definition}[theorem]{Definition}
\newtheorem{example}[theorem]{Example}

\theoremstyle{remark}
\newtheorem{remark}[theorem]{Remark}

\makeatletter
   
   \@addtoreset{equation}{section}
   \newcommand{\setword}[2]{%
   \phantomsection
   #1\def\@currentlabel{\unexpanded{#1}}\label{#2}%
   }
\makeatother

\begin{document}

\title{\bf Maximal Stabilizable Subspace of Stochastic Linear Systems}

\author{
Jingrui Sun\thanks{
Department of Mathematics and SUSTech International Center for Mathematics, Southern University of Science and Technology, Shenzhen, Guangdong 518055, China (Email: sunjr@sustech.edu.cn). The author is supported by the National Natural Science Foundation of China (Grant No. 12671536) and the Shenzhen Science and Technology Program (Grant No. JCYJ20250604144337051).
}
~~~
Lvning Yuan\thanks{School of Mathematics and Computing Science,
Guangxi Colleges and Universities Key Laboratory of Data Analysis and
Computation, Guilin University of Electronic Technology, Guilin, 541004,
China (Email: yuanln@guet.edu.cn).
This author is supported by the Tianyuan Fund for Mathematics of NSFC (Grant No. 12626733).
}
~~~
Xurun Zuo\thanks{Corresponding author. Department of Mathematics, Southern University of Science and Technology, 
Shenzhen, 518055, China (Email: 12331006@mail.sustech.edu.cn).}
}

\maketitle

\no{\bf Abstract.}
This paper studies the stabilizability of stochastic linear systems from individual initial states. 
We characterize the maximal stabilizable subspace, consisting of all stabilizable initial states, through a Riccati equation.
Then we prove that a single constant feedback matrix stabilizes the system from every initial state in this subspace. 
Consequently, open-loop and closed-loop stabilizability are equivalent from each initial state. 
For uncontrolled systems, we develop a finite procedure for computing the maximal stable subspace through successive kernel restrictions determined by positive semidefinite eigenmatrices of a Lyapunov operator.
For controlled systems, we propose two alternative methods for computing the maximal stabilizable subspace, based on successive dimension reduction and semidefinite programming, respectively.
For backward-structured systems, we simplify the reduction and characterize this subspace via an algebraic Riccati equation.
Finally, for nonhomogeneous stochastic linear systems, we characterize admissible initial states and provide a closed-loop representation of all admissible controls.

\ms

\no{\bf Key words.} Stochastic linear systems, maximal stabilizable subspace, maximal stable subspace, Riccati equations, semidefinite programming, Hautus-type criteria.

\ms

\no{\bf MSC codes.} 93D15, 93E15, 93E03, 60H10.

\section{Introduction}
\label{Sec:Intro}

Let $(\Om,\sF,\dbP)$ be a complete probability space on which a standard one-dimensional Brownian motion $W=\{W(t);t\geq0\}$ is defined, and let $\dbF=\{\sF_t\}_{t\geq0}$ be the usual augmentation of the natural filtration generated by $W$.
Denote by $L_{\dbF}^2(0,\infty;\dbR^m)$ the space of all $\dbF$-progressively measurable, square-integrable $\dbR^m$-valued processes on $[0,\infty)$.
Consider the following controlled linear stochastic differential equation (SDE, for short):
\begin{equation}
\label{eq:system}
    \begin{cases}
        dX(s)=[AX(s)+Bu(s)]ds+[CX(s)+Du(s)]dW(s),\quad s\geq0,\\
        X(0)=x\in\dbR^n,
    \end{cases}
\end{equation}
where $A,C\in\dbR^{n\times n}$ and $B,D\in\dbR^{n\times m}$ are constant matrices.
Denote the solution of \eqref{eq:system} by $X(\cdot;x,u)$.
We say that system \eqref{eq:system} is {\it open-loop $L^2$-stabilizable from $x$} if there exists a control $u\in L_{\dbF}^2(0,\infty;\dbR^m)$ such that $X(\cdot;x,u)\in L_{\dbF}^2(0,\infty;\dbR^n)$, and such a control $u$ is called an {\it admissible control from $x$}.
We say that system \eqref{eq:system} is {\it closed-loop $L^2$-stabilizable from $x$} if there exists a constant matrix $\Theta\in\dbR^{m\times n}$ such that the solution $X_{\Theta}(\cdot;x)$ of the {\it closed-loop system}
\begin{align}
\label{eq:closed-loop-system}
    \begin{cases}
        dX_{\Theta}(s)=(A+B\Theta)X_{\Theta}(s)ds+(C+D\Theta)X_{\Theta}(s)dW(s),\\
        X_{\Theta}(0)=x
    \end{cases}
\end{align}
belongs to $L_{\dbF}^2(0,\infty;\dbR^n)$, and such a matrix $\Theta$ is called a {\it stabilizer from $x$}.

\ms

System \eqref{eq:system} is said to be $L^2$-stabilizable if it admits a common stabilizer for all initial states $x\in\dbR^n$.
This property has been extensively studied in the literature.
Wonham \cite{wonham1967,wonham1968} investigated the stabilizability of stochastic linear systems under small-noise conditions and developed the associated generalized Riccati equations.
Willems and Willems \cite{willems1976} established Riccati criteria for feedback stabilizability of stochastic linear systems with state- and control-dependent noise.
Ait Rami and El Ghaoui \cite{ait1996} and Ait Rami and Zhou \cite{ait2000} studied the connections among the stabilizability of stochastic linear systems, Riccati equations and linear matrix inequalities.
Using semidefinite programming, Yao et al. \cite{yao2001} analyzed the stability and optimality of feedback controls for infinite-horizon indefinite stochastic linear-quadratic problems.
From a spectral perspective, Zhang and Chen \cite{zhang2004} characterized the stabilizability of stochastic linear systems.
Damm \cite{damm2007} investigated the connection between the detectability of stochastic systems and the stabilizability of their dual systems, and Zhang et al. \cite{zhang2008} studied critical stabilizability via generalized Lyapunov equations.
Sun and Yong \cite{sun-yong2018,Sun-Yong2020} proved that open-loop $L^2$-stabilizability from every initial state is equivalent to the existence of a common linear feedback stabilizer and provided a corresponding characterization via an algebraic Riccati equation.
For backward-structured stochastic linear systems, Sun \cite{sun2026} established Hautus-type criteria for stabilizability.
The stabilizability of linear mean-field stochastic systems has also been investigated using algebraic Riccati equations, linear matrix inequalities, and spectral analysis; see \cite{huang2015,ma2019,qi2019,li2021}.

\ms

The aforementioned studies mainly focus on equivalent characterizations of the stabilizability of stochastic linear systems. 
However, since not all stochastic linear systems are stabilizable, it is of interest to identify the set of initial states from which a given system can be stabilized.
To the best of our knowledge, relatively few studies have addressed this problem.
For deterministic systems, Ait Rami and Moore \cite{ait2016} obtained a semidefinite characterization of the projection onto the stabilizable subspace and a feedback law that stabilizes every initial state in that subspace.
Imadh \cite{imadh2025} studied the partial stability and stabilizability of stochastic linear systems and proposed equivalent conditions in terms of Lyapunov equations. 
However, a complete characterization of the set of all initial states from which a given stochastic system can be stabilized is still lacking.

\ms 

The primary aim of this paper is to characterize the set of all initial states from which a given stochastic system can be stabilized.
The main contributions of this paper, presented in the order in which they appear in the paper, are summarized as follows.

\ms

(i) We first study the maximal stable subspace $\cD$ of the uncontrolled system
\begin{align}
\label{eq:uncontrolled-system}
\begin{cases}
    dX(s)=AX(s)ds+CX(s)dW(s),\quad s\geq0,\\
    X(0)=x.
\end{cases}
\end{align}
Using positive semidefinite eigenmatrices of the associated Lyapunov operator, we develop a finite procedure for determining $\cD$ from the coefficient matrices $A$ and $C$ in \autoref{thm:maximal-stable-subspace-iteration}.
We further show in \autoref{thm:reduced-stable} that $\cD$ is invariant under both $A$ and $C$, and system \eqref{eq:uncontrolled-system} can be reduced to a lower-dimensional $L^2$-stable system. 
Based on this reduction, \autoref{thm:stable-nonhomogeneous} 
characterizes the initial states for which the corresponding nonhomogeneous system admits a square-integrable solution.

\ms

(ii) For system \eqref{eq:system}, \autoref{thm:maximal-stabilizable-set} characterizes the maximal stabilizable subspace $\sE$ through a Riccati equation, namely,
\begin{align*}
    \sE=\im\left(\lim_{s\to\infty}[I+P(s)]^{-1}\right),
\end{align*}
where $P(\cdot)$ is the solution of \eqref{eq:Riccati}.
By constructing a reduced $L^2$-stabilizable system in \autoref{thm:reduced-system}, we establish in \autoref{thm:point-open-closed-loop-equivalent} the equivalence between open-loop and closed-loop $L^2$-stabilizability from $x$, and obtain a common stabilizer for all $x\in\sE$.
For the nonhomogeneous system \eqref{eq:general-system}, we use this common stabilizer in \autoref{thm:nonhomogeneous-stabilizable} to characterize the admissible initial states and represent all admissible controls via the closed-loop system \eqref{eq:closed-loop-system-general}.

\ms

(iii) Since computing the maximal stabilizable subspace $\sE$ via the Riccati equation \eqref{eq:Riccati} can be difficult, we develop two alternative methods for determining $\sE$.
In \autoref{thm:maximal-stabilizable-subspace-iteration}, we present a finite procedure based on successive dimension reduction.
In \autoref{thm:SP}, we show that the orthogonal projection onto $\sE$ can be obtained by solving a semidefinite programming problem with a trace maximization objective.
For the backward-structured SDE \eqref{eq:SDE-backward-t=0}, we establish a simplified dimension reduction procedure based on a Hautus-type criterion in \autoref{thm:backward-iteration} and characterize $\sE$ as the range of the largest symmetric solution of an algebraic Riccati equation in \autoref{thm:sE-algebraic-Riccati-equation-backward}.

\ms

The paper is organized as follows.
\autoref{sec:preliminaries} introduces the notation and the relevant notions of stability and stabilizability.
\autoref{sec:maximal-stable-subspace} presents a finite procedure to compute the maximal stable subspace and characterizes the initial states for which the corresponding nonhomogeneous uncontrolled systems admit square-integrable solutions.
\autoref{sec:maximal-stabilizable-subspace} gives a characterization of the maximal stabilizable subspace in terms of a Riccati equation and provides a closed-loop representation of all admissible controls.
Finally, \autoref{sec:compute-maximal-stabilizable-subspace} develops two methods for computing the maximal stabilizable subspace, based on dimension reduction and semidefinite programming, and specializes both methods to backward-structured systems.

\section{Preliminaries}
\label{sec:preliminaries}

In this section, we introduce the notation used throughout the paper and define the notions of stability and stabilizability.

\ms

For integers $n,m\geq1$, let $\dbR^{n\times m}$ be the space of real $n\times m$ matrices, endowed with the Frobenius inner product
\begin{align*}
    \lan M,N\ran\triangleq\tr(M^{\top}N),\quad M,N\in\dbR^{n\times m}
\end{align*}
and the associated norm $|\cdot|$, where $\tr$ denotes the trace of a square matrix.
For a matrix $M\in\dbR^{m\times n}$, we denote its transpose, Moore--Penrose inverse, range, and kernel by $M^{\top}$, $M^{\dagger}$, $\im M$, and $\ker M$, respectively.
The identity matrix in $\dbR^{n\times n}$ is denoted by $I_n$, or simply by $I$ when no confusion can arise.
Let $\dbS^n$ be the space of real symmetric $n\times n$ matrices, and let $\dbS_+^n$ and $\bar\dbS_+^n$ denote its positive definite and positive semidefinite cones, respectively.
For $M,N\in\dbS^n$, the notation $M\geq N$ (resp., $M>N$) means that $M-N$ is positive semidefinite (resp., positive definite).
For a subspace $U\subset\dbR^n$, $U^{\perp}$ denotes its orthogonal complement.
For a linear operator $\cL$ on $\dbS^n$, $\sigma(\cL)$ denotes its spectrum, with complex eigenvalues included, and $\Re\lambda$ denotes the real part of $\lambda$.
We write $\dbN_+=\{1,2,\cdots\}$.

\ms

Recall the probability space $(\Omega,\sF,\dbP)$ and the filtration $\dbF=\{\sF_t\}_{t\geq0}$.
For a random vector $\xi$, we write $\xi\in\sF_t$ to mean that $\xi$ is $\sF_t$-measurable.
For a stochastic process $X$, we write $X\in\dbF$ if $X$ is progressively measurable with respect to $\dbF$.
For $0\leq t<T<\infty$ and a linear subspace $U\subset\dbR^n$, we also introduce the following spaces:
\begin{align*}
    C([0,T];\dbS^n)&\triangleq\{u:[0,T]\to\dbS^n\ |\ u\text{ is continuous on }[0,T]\},\\
    L^2_{\sF_t}(\Omega;U)&\triangleq\{\xi:\Omega\to U\ |\ \xi\in\sF_t,\dbE|\xi|^2<\infty\},\\
    L_{\dbF}^2(t,T;U)&\triangleq\left\{u:[t,T]\times\Omega\to U\ \Big|\ u\in\dbF,\dbE\int_t^T|u(s)|^2ds<\infty\right\},\\
    L_{\dbF}^2(t,\infty;U)&\triangleq\left\{u:[t,\infty)\times\Omega\to U\ \Big|\ u\in\dbF,\dbE\int_t^{\infty}|u(s)|^2ds<\infty\right\}.
\end{align*}

\ms

We first introduce some notions about the uncontrolled system \eqref{eq:uncontrolled-system}.
Denote the solution of \eqref{eq:uncontrolled-system} by $X(\cdot;x)$.
System \eqref{eq:uncontrolled-system} is also denoted by $[A,C]$.

\begin{definition}
\label{def:stable}
    System $[A,C]$ is said to be 
    \begin{enumerate}[(i)]
        \item {\it $L^2$-stable from $x$} if $X(\cdot;x)\in L_{\dbF}^2(0,\infty;\dbR^n)$.
        \item {\it asymptotically mean-square stable from $x$} if $\lim_{s\to\infty}\dbE|X(s;x)|^2=0$.
        \item {\it exponentially mean-square stable from $x$} if there exist constants $K,\lambda>0$ such that 
        \begin{align*}
            \dbE|X(s;x)|^2\leq Ke^{-\lambda s}|x|^2,\quad\forall s\geq0.
        \end{align*}
        \item {\it $L^2$-stable} if it is $L^2$-stable from every $x\in\dbR^n$.
    \end{enumerate}
\end{definition}

The equivalence of (i)-(iii) in \autoref{def:stable} was stated in \cite{imadh2025}.
For completeness, we provide a proof based on the following elementary result.

\begin{lemma}
\label{lem:matrix-stale-set}
    Let $A\in\dbR^{n\times n}$ and define three subspaces of $\dbR^n$ by
    \begin{align*}
    &\cS_a\triangleq\left\{x\in\dbR^n:\lim_{t\to\infty}|e^{tA}x|=0\right\},\\
    &\cS_e\triangleq\left\{x\in\dbR^n:\exists K,\lambda>0\text{ such that }|e^{tA}x|\leq Ke^{-\lambda t}|x|,\forall t\geq0\right\},\\
    &\cS_i\triangleq\left\{x\in\dbR^n:\int_0^{\infty}|e^{tA}x|dt<\infty\right\}.
\end{align*}
Then $\cS_a=\cS_e=\cS_i$.
    Moreover, there exist constants $K,\lambda>0$ such that
    \begin{align*}
        |e^{tA}x|\leq Ke^{-\lambda t}|x|,\quad\forall t\geq0,\quad\forall x\in\cS_a.
    \end{align*}
    In particular, $\cS_a=\dbR^n$ if and only if $\max\{\Re\lambda:\lambda\in\sigma(A)\}<0$.
\end{lemma}

\begin{proof}
    Let $\lambda_1,\cdots,\lambda_k$ be the distinct eigenvalues of $A$, with algebraic multiplicities $r_1,\cdots,r_k$, respectively.
    Regarding $A$ as an operator on $\dbC^n$, define 
    \begin{align*}
        V_j\triangleq\ker(A-\lambda_jI)^{r_j},\quad N_j\triangleq(A-\lambda_j I)|_{V_j},\quad1\leq j\leq k.
    \end{align*}
    Then every $V_i$ is $A$-invariant and $\dbC^n=V_1\oplus\cdots\oplus V_k$.
    For any $x\in\dbR^n$, there exists a unique decomposition $x=v_1+\cdots+v_k$, where $v_i\in V_i$.
    Since $e^{At}V_j\subset V_j$, the decomposition $e^{At}x=\sum_{j=1}^ke^{At}v_j$ is also the decomposition relative to $V_1\oplus\cdots\oplus V_k$.
    Hence, there exists a constant $c>0$ such that 
    \begin{align*}
        |e^{At}v_j|\leq c|e^{At}x|,\quad\forall 1\leq j\leq k,\quad\forall t\geq0.
    \end{align*}
    We prove the result by establishing the following chain of inclusions: 
    \begin{align*}
        \cS_a\subset\dbR^n\cap(\oplus_{\Re\lambda_j<0}V_j)\subset\cS_e\subset\cS_i\subset\cS_a.
    \end{align*}
    
    Suppose that $x\in\cS_a$.
    If $x=0$, then $x\in\dbR^n\cap(\oplus_{\Re\lambda_j<0}V_j)$.
    Now suppose that $x\neq0$.
    Then $\lim_{t\to\infty}|e^{At}x|=0$, and consequently $\lim_{t\to\infty}|e^{At}v_j|=0$ for any $1\leq j\leq k$.
    Fix $j$ such that $v_j\neq0$.
    Since $N_j^{r_j}=0$, there exists an integer $q_j\in\{0,\cdots,r_j-1\}$ such that $N_j^{q_j}v_j\neq0$ and $N_j^{q_j+1}v_j=0$.
    Therefore, 
    \begin{align*}
        \lim_{t\to\infty}t^{-q_j}e^{-\lambda_jt}e^{At}v_j=\lim_{t\to\infty}t^{-q_j}e^{N_jt}v_j=\lim_{t\to\infty}t^{-q_j}\sum_{l=0}^{q_j}\frac{t^l}{l!}N_j^lv_j=\frac{1}{q_j!}N_j^{q_j}v_j\neq0,
    \end{align*}
    which implies that $\Re\lambda_j<0$.
    Hence, $x\in\dbR^n\cap(\oplus_{\Re\lambda_j<0}V_j)$ and $\cS_a\subset\dbR^n\cap(\oplus_{\Re\lambda_j<0}V_j)$.
    
    Define $\cJ=\{\Re\lambda_j:\Re\lambda_j<0,1\leq j\leq k\}$.
    If $\cJ=\emptyset$, $\dbR^n\cap(\oplus_{\Re\lambda_j<0}V_j)=\{0\}\subset\cS_e$.
    Now assume that $\cJ\neq\emptyset$.
    Let $0\neq x\in\dbR^n\cap(\oplus_{\Re\lambda_j<0}V_j)$.
    Then  
    \begin{align*}
    |e^{At}x|&\leq\sum_{\Re\lambda_j<0}|e^{At}v_j|=\sum_{\Re\lambda_j<0}|e^{\lambda_jt}e^{N_jt}v_j|=\sum_{\Re\lambda_j<0}e^{t\Re\lambda_j}\Big|\sum_{l=0}^{r_j-1}\frac{t^l}{l!}N_j^lv_j\Big|\\
    &\leq\sum_{\Re\lambda_j<0}e^{t\Re\lambda_j}\sum_{l=0}^{r_j-1}\frac{t^l}{l!}|N_j|^l|v_j|\leq Ke^{-\lambda t}|x|,\quad\forall t\geq0,
    \end{align*}
where $K>0$ is a constant independent of $x$ and $0<\lambda<-\max\cJ$.
Hence, $x\in\cS_e$ and $\dbR^n\cap(\oplus_{\Re\lambda_j<0}V_j)\subset\cS_e$.

Finally, suppose that $x\in\cS_i$.
Set $c=\max_{0\leq r\leq1}|e^{-rA}|$.
For any $t\geq0$ and $s\in[t,t+1]$, we have
\begin{align*}
    |e^{tA}x|=\int_t^{t+1}|e^{tA}x|ds=\int_t^{t+1}|e^{-(s-t)A}e^{sA}x|ds\leq c\int_t^{t+1}|e^{sA}x|ds.
\end{align*}
By $\int_0^{\infty}|e^{tA}x|dt<\infty$, we have $\lim_{t\to\infty}|e^{tA}x|=0$ and $x\in\cS_a$.
Hence, $\cS_i\subset\cS_a$.
The inclusion $\cS_e\subset\cS_i$ follows directly.
Hence, $\cS_a=\cS_e=\cS_i=\dbR^n\cap(\oplus_{\Re\lambda_j<0}V_j)$.
Note that $\cS_e=\dbR^n$ if and only if $\oplus_{\Re\lambda_j<0}V_j=\dbC^n$, which is equivalent to $\max\{\Re\lambda:\lambda\in\sigma(A)\}<0$.
This completes the proof.
\end{proof}

\begin{proposition}
    For any $x\in\dbR^n$, the following statements are equivalent.
    \begin{enumerate}[(i)]
        \item System $[A,C]$ is $L^2$-stable from $x$.
        \item System $[A,C]$ is asymptotically mean-square stable from $x$.
        \item System $[A,C]$ is exponentially mean-square stable from $x$.
    \end{enumerate}
\end{proposition}

\begin{proof}
    The implications (iii) $\implies$ (i) and (iii) $\implies$ (ii) are immediate.
   Define
    \begin{align*}
        M(s)=\dbE[X(s;x)X(s;x)^{\top}],\quad s\geq0.
    \end{align*}
    Applying It\^o's formula to $X(\cdot;x)X(\cdot;x)^{\top}$ and taking expectations, we obtain
    \begin{align*}
        \dot M(s)=\cL_{(A^{\top},C^{\top})}(M(s)),\quad M(0)=xx^{\top},
    \end{align*}
    where $\cL_{(A^{\top},C^{\top})}:\dbS^n\to\dbS^n$ is defined by 
    \begin{align*}
        \cL_{(A^{\top},C^{\top})}(H)=AH+HA^{\top}+CHC^{\top},\quad H\in\dbS^n.
    \end{align*} 
    Then $M(s)=e^{s\cL_{(A^{\top},C^{\top})}}(xx^{\top})$ for any $s\geq0$.
    Since $M(s)$ is positive semidefinite, we have
    \begin{align*}
        |M(s)|\leq\tr M(s)=\dbE|X(s;x)|^2\leq\sqrt{n}|M(s)|,\quad s\geq0.
    \end{align*}
    Suppose that (i) or (ii) holds.
    Then, respectively,
    \begin{align*}
        \int_0^{\infty}|M(s)|ds<\infty\quad\text{or}\quad\lim_{s\to\infty}|M(s)|=0.
    \end{align*}
    Since $\cL_{(A^{\top},C^{\top})}$ is a linear operator on the finite-dimensional space $\dbS^n$, \autoref{lem:matrix-stale-set} yields that there exist constants $K,\lambda>0$ such that
    \begin{align*}
        \dbE |X(s;x)|^2=\tr M(s)\leq\sqrt{n}|M(s)|\leq Ke^{-\lambda s}|M(0)|=Ke^{-\lambda s}|x|^2,\quad\forall s\geq0.
    \end{align*}
    Thus, (iii) holds, completing the proof.
\end{proof}

We now consider the set of all initial states $x\in\dbR^n$ such that system $[A,C]$ is $L^2$-stable from $x$.
This set is called the {\it maximal stable subspace} of $[A,C]$ and is denoted by
\begin{align}
\label{eq:cD}
    \cD\equiv\cD[A,C]\triangleq\left\{x\in\dbR^n:\dbE\int_0^{\infty}|X(s;x)|^2ds<\infty\right\}.
\end{align}

\ms

We next consider the controlled system \eqref{eq:system}.
System \eqref{eq:system} is also denoted by $[A,C;B,D]$.
Although our main focus is system \eqref{eq:system} with initial time $t=0$, it is convenient to consider the following nonhomogeneous system with an arbitrary initial time $t\geq0$:
\begin{align}
\label{eq:general-system}
    \begin{cases}
        dX(s)=[AX(s)+Bu(s)+b(s)]ds+[CX(s)+Du(s)+\sigma(s)]dW(s),\quad s\geq t,\\
        X(t)=\eta\in L_{\sF_t}^2(\Omega;\dbR^n),
    \end{cases}
\end{align}
where $b,\sigma\in L_{\dbF}^2(t,\infty;\dbR^n)$. 
Denote the solution of \eqref{eq:general-system} by $X(\cdot;t,\eta,u,b,\sigma)$, $X(\cdot;t,\eta,u,0,0)$ by  $X(\cdot;t,\eta,u)$, and $X(\cdot;0,x,u)$ by $X(\cdot;x,u)$.
Denote the solution of equation \eqref{eq:closed-loop-system} by $X_{\Theta}(\cdot;x)$.

\begin{definition}
    A control $u\in L_{\dbF}^2(t,\infty;\dbR^m)$ is called {\it admissible for the initial pair $(t,\eta)$} if $X(\cdot;t,\eta,u,b,\sigma)\in L_{\dbF}^2(t,\infty;\dbR^n)$.
    When $b=\sigma=0$ and $(t,\eta)=(0,x)$, such a control is simply called {\it admissible from $x$}. 
    System \eqref{eq:system} is said to be {\it open-loop $L^2$-stabilizable from $x$} if it admits an admissible control from $x$.
    System \eqref{eq:system} is {\it open-loop $L^2$-stabilizable} if it is open-loop $L^2$-stabilizable from every $x\in\dbR^n$.
\end{definition}

\begin{definition}
    System \eqref{eq:system} is {\it closed-loop $L^2$-stabilizable from $x$} if there exists a constant matrix $\Theta\in\dbR^{m\times n}$ such that $X_{\Theta}(\cdot;x)\in L_{\dbF}^2(0,\infty;\dbR^n)$, and such a matrix is called a {\it stabilizer} of system \eqref{eq:system} from $x$.
    System \eqref{eq:system} is {\it closed-loop $L^2$-stabilizable} if it admits a common stabilizer for all initial states $x\in\dbR^n$.
\end{definition}

By \cite[Theorem 3.3.5]{Sun-Yong2020}, system \eqref{eq:system} is open-loop $L^2$-stabilizable if and only if it is closed-loop $L^2$-stabilizable.
We will show that open-loop and closed-loop $L^2$-stabilizability are equivalent for each initial state and that a common stabilizer exists for all initial states in the maximal stabilizable subspace, which will be introduced below.

\ms

We now define the main object of this paper.
Let 
\begin{align}
\label{eq:sE}
     \sE[A,C;B,D]\triangleq\big\{x\in\dbR^n:\exists u\in L_{\dbF}^2(0,\infty;\dbR^m)\text{ such that }X(\cdot;x,u)\in L_{\dbF}^2(0,\infty;\dbR^n)\big\}.
\end{align}
The set $\sE[A,C;B,D]$ consists of all initial states from which system \eqref{eq:system} is open-loop $L^2$-stabilizable.
For simplicity, denote $\sE[A,C;B,D]$ by $\sE$.
By the linearity of the state equation, if $u_1$ and $u_2$ are admissible from $x_1$ and $x_2$, respectively, then $\alpha u_1+\beta u_2$ is admissible from $\alpha x_1+\beta x_2$ for any $\alpha,\beta\in\dbR$.
Hence, $\sE$ is a linear subspace of $\dbR^n$ and is therefore closed.
We call $\sE$ the {\it maximal stabilizable subspace} of system \eqref{eq:system}.

\ms

Finally, we introduce the notion of an invariant subspace for $[A,C]$ and recall the following characterization from \cite[Lemma 3.7]{sun2026}.

\begin{definition}
    A subspace $U\subset\dbR^n$ is called {\it $[A,C]$-invariant} if, for every $x\in U$,
    \begin{align*}
        X(s;x)\in U\quad\as,\quad\forall s\geq0.
    \end{align*}
\end{definition}

\begin{lemma}
\label{lem:A-C-invariant}
    A subspace $U\subset\dbR^n$ is $[A,C]$-invariant if and only if $U$ is invariant under both $A$ and $C$. 
\end{lemma}

\section{Maximal stable subspace}
\label{sec:maximal-stable-subspace}

In this section, we characterize the maximal stable subspace of system \eqref{eq:uncontrolled-system} and develop a finite-step procedure for computing it.
Moreover, we extend our analysis to the corresponding nonhomogeneous system.

\ms

To characterize $\cD$, we introduce the linear operator $\cL_{(A,C)}:\dbS^n\to\dbS^n$ associated with system $[A,C]$, defined by 
\begin{align*}
    \cL_{(A,C)}(H)=HA+A^{\top}H+C^{\top}HC,\quad H\in\dbS^n.
\end{align*}
The following lemma provides the basic reduction step for computing $\cD$.

\begin{lemma}
\label{lem:cD-kerH}
    Suppose that there exist $H\in\bar\dbS_+^n\setminus\{0\}$ and $\lambda\geq0$ such that 
    \begin{align*}
        \cL_{(A,C)}(H)=\lambda H.
    \end{align*}
    Then the following results hold.
    \begin{enumerate}[(i)]
        \item $\cD\subset\ker H$.
        \item Suppose that $0<r\triangleq\dim\ker H<n$ and let $N_1\in\dbR^{n\times r}$ be a matrix whose columns form an orthonormal basis of $\ker H$.
        Let 
        \begin{align*}
            A_1=N_1^{\top}AN_1,\quad C_1=N_1^{\top}CN_1
        \end{align*}
        and $\cD_1$ be the maximal stable subspace of system $[A_1,C_1]$.
        Then $\cD=N_1\cD_1$.
    \end{enumerate}
\end{lemma}

\begin{proof}
    (i) Fix $x\in\cD$ and denote $X(\cdot)\triangleq X(\cdot;x)$.
    Then $\dbE\int_0^{\infty}|X(s)|^2ds<\infty$.
    Applying It\^o's formula to $X^{\top}HX$ and taking expectations, we obtain
    \begin{align*}
        d\dbE[X(s)^{\top}HX(s)]=\dbE[X(s)^{\top}\cL_{(A,C)}(H)X(s)]ds=\lambda\dbE[X(s)^{\top}HX(s)]ds,
    \end{align*}
    which implies that 
    \begin{align*}
        \dbE[X(s)^{\top}HX(s)]=e^{\lambda s}x^{\top}Hx\geq x^{\top}Hx.
    \end{align*}
    Then, for any $T>0$,
    \begin{align*}
        Tx^{\top}Hx\leq\int_0^T\dbE[X(s)^{\top}HX(s)]ds\leq|H|\dbE\int_0^{\infty}|X(s)|^2ds<\infty.
    \end{align*}
    Dividing by $T$ and letting $T\to\infty$ yields $x^{\top}Hx=0$.
    Since $H$ is positive semidefinite, $Hx=0$.
    This proves $\cD\subset\ker H$.

    (ii) For any $y\in\ker H$, the identity $\cL_{(A,C)}(H)=\lambda H$ gives 
    \begin{align*}
        y^{\top}C^{\top}HCy=y^{\top}\cL_{(A,C)}(H)y=\lambda y^{\top}Hy=0.
    \end{align*}
    Since $H$ is positive semidefinite, $HCy=0$.
    Moreover,
    \begin{align*}
        HAy=(\lambda H-A^{\top}H-C^{\top}HC)y=0.
    \end{align*}
    Thus, 
    \begin{align*}
        A\ker H\subset\ker H,\quad C\ker H\subset\ker H.
    \end{align*}
    Since $N_1N_1^{\top}$ is the orthogonal projection onto $\ker H$, we obtain
    \begin{align*}
        AN_1=N_1A_1,\quad CN_1=N_1C_1.
    \end{align*}
    For any $x_1\in\dbR^r$, let $X_1(\cdot;x_1)$ denote the solution of 
    \begin{align*}
        dX_1(s)=A_1X_1(s)ds+C_1X_1(s)dW(s),\quad X_1(0)=x_1.
    \end{align*}
    By the preceding identities and uniqueness of solutions, we obtain
    \begin{align*}
        X(s;N_1x_1)=N_1X_1(s;x_1)\quad\as,\forall s\geq0.
    \end{align*}
    Since $N_1^{\top}N_1=I_r$,
    \begin{align*}
        \dbE\int_0^{\infty}|X(s;N_1x_1)|^2ds=\dbE\int_0^{\infty}|X_1(s;x_1)|^2ds.
    \end{align*}
    Consequently, 
    \begin{align*}
        N_1\cD_1=\cD\cap\im N_1=\cD,
    \end{align*}
    where the last equality follows from (i) and $\im N_1=\ker H$.
    This completes the proof.
\end{proof}

Combining \autoref{lem:cD-kerH} with the spectral characterization of $L^2$-stability, we obtain the following finite-step procedure for computing $\cD$.

\begin{theorem}
\label{thm:maximal-stable-subspace-iteration}
    The maximal stable subspace $\cD$ defined by \eqref{eq:cD} can be computed by the following procedure.
    Set
    \begin{align*}
        r_0=n,\quad (A_0,C_0)=(A,C),\quad N_0=I_n.
    \end{align*}
    At each stage $j\geq0$, define 
    \begin{align*}
        s_j\triangleq\max\{\Re(\lambda):\lambda\in\sigma(\cL_{(A_j,C_j)})\}.
    \end{align*}
    \begin{enumerate}[(i)]
        \item If $s_j<0$, terminate the procedure and obtain
        \begin{align*}
            \cD=\im(N_0N_1\cdots N_j).
        \end{align*}
        \item If $s_j\geq0$, choose any 
        \begin{align*}
            H_j\in\bar\dbS_+^{r_j}\setminus\{0\}\text{ such that }\cL_{(A_j,C_j)}(H_j)=s_jH_j,
        \end{align*}
        and set $r_{j+1}=\dim\ker H_j$.
        If $r_{j+1}=0$, terminate the procedure and obtain $\cD=\{0\}$.
        Otherwise, let $N_{j+1}\in\dbR^{r_j\times r_{j+1}}$ be a matrix whose columns form an orthonormal basis of $\ker H_j$, and define
        \begin{align*}
            A_{j+1}=N_{j+1}^{\top}A_jN_{j+1},\quad C_{j+1}=N_{j+1}^{\top}C_jN_{j+1}.
        \end{align*}
        Then proceed to stage $j+1$.
    \end{enumerate}
    The procedure terminates after at most $n$ spectral tests.
\end{theorem}

\begin{proof}
    Let $\cD_j$ denote the maximal stable subspace of the system $[A_j,C_j]$, so that $\cD_0=\cD$.
    By \cite[Propositions 7 and 8]{damm2007}, there exists $H_j\in\bar\dbS_+^{r_j}\setminus\{0\}$ such that $\cL_{(A_j,C_j)}(H_j)=s_jH_j$ at every stage $j$.
    Whenever the procedure proceeds to stage $j+1$, \autoref{lem:cD-kerH} (ii) gives $\cD_j=N_{j+1}\cD_{j+1}$.
    Consequently, at every stage $j$ reached by the procedure,
    \begin{align*}
        \cD=N_0N_1\cdots N_j\cD_j.
    \end{align*}
    If $s_j<0$, then \cite[Theorem 1.5.3]{damm2004} implies that $[A_j,C_j]$ is $L^2$-stable.
    Hence, $\cD_j=\dbR^{r_j}$, and therefore
    \begin{align*}
        \cD=\im(N_0N_1\cdots N_j).
    \end{align*}
    If $s_j\geq0$ and $r_{j+1}=0$, \autoref{lem:cD-kerH} (i) yields 
    \begin{align*}
        \cD_j\subset\ker H_j=\{0\},
    \end{align*}
    and consequently $\cD=\{0\}$.
    If $s_j\geq0$ and $r_{j+1}>0$, then $H_j\neq0$ implies that $1\leq r_{j+1}<r_j$.
    The procedure therefore continues to stage $j+1$ with a strictly smaller state dimension.
    Thus, the spectral tests are performed in strictly decreasing positive dimensions starting from $n$, and the procedure terminates after at most $n$ tests.
    This completes the proof.
\end{proof}

We next show that $\cD$ is $[A,C]$-invariant, which allows us to restrict the system to $\cD$ and obtain a $L^2$-stable reduced system.

\begin{theorem}
\label{thm:reduced-stable}
    \begin{enumerate}[(i)]
        \item $\cD$ is invariant under both $A$ and $C$.
        Consequently, $\cD$ is $[A,C]$-invariant.
        \item Suppose that $0<r\triangleq\dim\cD<n$.
        Let $V_1\in\dbR^{n\times r}$ have orthonormal columns spanning $\cD$.
    Let 
    \begin{align}
    \label{eq:reduced-coefficients}
        \dbA=V_1^{\top}AV_1,\quad\dbC=V_1^{\top}CV_1.
    \end{align}
    Then system $[\dbA,\dbC]$ is $L^2$-stable.
    \end{enumerate}
\end{theorem}

\begin{proof}
    (i) The assertion is immediate if $\cD=\{0\}$.
    Suppose that $\cD\neq\{0\}$.
    Let $j$ be the terminal stage of the procedure in \autoref{thm:maximal-stable-subspace-iteration}, and set 
    \begin{align*}
        N=N_0N_1\cdots N_j,
    \end{align*}
    where $N_0,\cdots,N_j$ are the matrices constructed by that procedure.
    Then $\cD=\im N$.
    As shown in the proof of \autoref{lem:cD-kerH} (ii),
    \begin{align*}
        A_{k}N_{k+1}=N_{k+1}A_{k+1},\quad C_kN_{k+1}=N_{k+1}C_{k+1},\quad0\leq k<j.
    \end{align*}
    Iterating these identities yields  
    \begin{align*}
        AN=NA_j,\quad CN=NC_j.
    \end{align*}
    For any $x\in\cD$, there exists $y\in\dbR^{r_j}$ such that $x=Ny$.
    Hence, 
    \begin{align*}
        Ax=NA_jy\in\im N=\cD,\quad Cx=NC_jy\in\im N=\cD.
    \end{align*}
    Hence, $\cD$ is invariant under both $A$ and $C$.
    Then $\cD$ is $[A,C]$-invariant by \autoref{lem:A-C-invariant}.

    (ii) Since $\cD$ is invariant under both $A$ and $C$ and $V_1V_1^{\top}$ is the orthogonal projection onto $\cD$, we obtain
    \begin{align*}
        AV_1=V_1V_1^{\top}AV_1=V_1\dbA,\quad CV_1=V_1V_1^{\top}CV_1=V_1\dbC.
    \end{align*}
    For any $y\in\dbR^r$, let $\eta(\cdot)$ be the solution of 
    \begin{align*}
        d\eta(s)=\dbA\eta(s)ds+\dbC\eta(s)dW(s),\quad\eta(0)=y.
    \end{align*}
    Then 
    \begin{align*}
        d(V_1\eta)=A(V_1\eta)ds+C(V_1\eta)dW,\quad V_1\eta(0)=V_1y\in\cD.
    \end{align*}
    By the uniqueness of solutions, we obtain
    \begin{align*}
        V_1\eta(s)=X(s;V_1y)\quad\as,\quad\forall s\geq0.
    \end{align*}
    Since $V_1^{\top}V_1=I_r$ and $V_1y\in\cD$, the definition of $\cD$ yields
    \begin{align*}
        \dbE\int_0^{\infty}|\eta(s)|^2ds=\dbE\int_0^{\infty}|V_1\eta(s)|^2ds=\dbE\int_0^{\infty}|X(s;V_1y)|^2ds<\infty.
    \end{align*}
    Since $y\in\dbR^r$ is arbitrary, system $[\dbA,\dbC]$ is $L^2$-stable.
    This completes the proof.
\end{proof}

Before turning to the nonhomogeneous system, we establish that the maximal stable subspace $\cD$ is independent of the initial time.

\begin{lemma}
\label{lem:cD-time}
    For each $t\geq0$, let $\Phi_t(\cdot)$ be the solution of the matrix-valued SDE
    \begin{align}
    \label{eq:fundamental-solution-t}
        \begin{cases}
            d\Phi_t(s)=A\Phi_t(s)ds+C\Phi_t(s)dW(s),\quad s\geq t,\\
            \Phi_t(t)=I_n.
        \end{cases}
    \end{align}
    Then
    \begin{align*}
        \cD=\left\{x\in\dbR^n:\dbE\int_t^{\infty}|\Phi_t(s)x|^2ds<\infty\right\},\quad\forall t\geq0.
    \end{align*}
\end{lemma}

\begin{proof}
    Fix $t\geq0$.
    Define 
    \begin{align*}
        \wt W(r)\triangleq W(t+r)-W(t),\quad\Psi(r)\triangleq\Phi_t(t+r),\quad r\geq0.
    \end{align*}
    Then $\wt W(\cdot)$ is a Brownian motion with respect to $\{\cF_{t+r}\}_{r\geq0}$, and 
    \begin{align*}
        d\Psi(r)=A\Psi(r)dr+C\Psi(r)d\wt W(r),\quad\Psi(0)=I_n.
    \end{align*}
    By uniqueness in law, $\Psi$ and $\Phi_0$ have the same law. 
    Consequently, for every $x\in\dbR^n$,
    \begin{align*}
        \dbE\int_t^{\infty}|\Phi_t(s)x|^2ds=\dbE\int_0^{\infty}|\Psi(r)x|^2dr=\dbE\int_0^{\infty}|\Phi_0(r)x|^2dr.
    \end{align*}
    The conclusion follows from the definition of $\cD$.
\end{proof}

We now characterize the initial states for which the corresponding nonhomogeneous system admits a square-integrable solution.

\begin{theorem}
\label{thm:stable-nonhomogeneous}
    Let $t\geq0$ and $b(\cdot),\sigma(\cdot)\in L_{\dbF}^2(t,\infty;\cD)$.
    Then the unique solution $X(\cdot)$ of the system 
    \begin{align}
    \label{eq:A-C-nonhomogeneous}
        \begin{cases}
            dX(s)=[AX(s)+b(s)]ds+[CX(s)+\sigma(s)]dW(s),\quad s\geq t,\\
            X(t)=\eta\in L_{\cF_t}^2(\Omega;\dbR^n)
        \end{cases}
    \end{align}
    belongs to $L_{\dbF}^2(t,\infty;\dbR^n)$ if and only if $\eta\in\cD$ almost surely.
    In this case, $X(s)\in\cD$ almost surely for any $s\geq t$.
\end{theorem}

\begin{proof}
    Sufficiency.
    Suppose that $\eta\in\cD$ almost surely and let $r=\dim\cD$.
    If $r=0$, then $\eta=0$ and $b=\sigma=0$, so $X=0$.
    Suppose that $r>0$ and choose $V_1\in\dbR^{n\times r}$ with orthonormal columns spanning $\cD$.
    Set $\dbA=V_1^{\top}AV_1$ and $\dbC=V_1^{\top}CV_1$.
    By \autoref{thm:reduced-stable}, with the case $r=n$ following directly from the definition of $\cD$, the system $[\dbA,\dbC]$ is $L^2$-stable.
    Hence, there exists $P\in\dbS_+^r$ such that
    \begin{align*}
        \dbA^{\top}P+P\dbA+\dbC^{\top}P\dbC+I_r=0;
    \end{align*}
    see, for example, \cite[Theorem 3.2.3]{Sun-Yong2020}.
    Define
    \begin{align*}
        \eta_1=V_1^{\top}\eta,\quad b_1=V_1^{\top}b,\quad\sigma_1=V_1^{\top}\sigma,
    \end{align*}
    and let $Y$ solve
    \begin{align*}
        \begin{cases}
            dY(s)=[\dbA Y(s)+b_1(s)]ds+[\dbC Y(s)+\sigma_1(s)]dW(s),\quad s\geq t,\\
            Y(t)=\eta_1.
        \end{cases}
    \end{align*}
    Applying It\^o's formula to $Y^{\top}PY$ on $[t,T]$ and taking expectations gives
    \begin{align*}
        &\dbE[Y(T)^{\top}PY(T)]+\dbE\int_t^T|Y(s)|^2ds\\
        &=\dbE[\eta_1^{\top}P\eta_1]+\dbE\int_t^T[2Y^{\top}Pb_1+2Y^{\top}\dbC^{\top}P\sigma_1+\sigma_1^{\top}P\sigma_1]ds\\
        &\leq\dbE[\eta_1^{\top}P\eta_1]+\frac{1}{2}\dbE\int_t^T|Y(s)|^2ds
        +K\dbE\int_t^T(|b_1(s)|^2+|\sigma_1(s)|^2)ds,
    \end{align*}
    where $K$ is independent of $T$.
    Dropping the nonnegative terminal term and letting $T\to\infty$, we obtain $Y\in L_{\dbF}^2(t,\infty;\dbR^r)$.
    Since $AV_1=V_1\dbA$, $CV_1=V_1\dbC$, and
    \begin{align*}
        \eta=V_1\eta_1,\quad b=V_1b_1,\quad\sigma=V_1\sigma_1,
    \end{align*}
    uniqueness of solutions gives $X=V_1Y$.
    Thus $X(\cdot)\in L_{\dbF}^2(t,\infty;\dbR^n)$ and $X(s)\in\cD$ almost surely for every $s\geq t$.

    Necessity.
    Suppose that the unique solution $X(\cdot)$ of
    system \eqref{eq:A-C-nonhomogeneous} belongs to $L_{\dbF}^2(t,\infty;\dbR^n)$.
    Let $X_0(\cdot)$ solve the SDE
    \begin{align*}
        dX_0(s)=[AX_0(s)+b(s)]ds+[CX_0(s)+\sigma(s)]dW(s),\quad X_0(t)=0.
    \end{align*}
    By the sufficiency just proved, $X_0(\cdot)\in L_{\dbF}^2(t,\infty;\dbR^n)$.
    Consequently, $Z(\cdot)\triangleq X(\cdot)-X_0(\cdot)\in L_{\dbF}^2(t,\infty;\dbR^n)$ and is given by $Z(\cdot)=\Phi_t(\cdot)\eta$, where $\Phi_t(\cdot)$ satisfies the matrix-valued SDE \eqref{eq:fundamental-solution-t}.
   Hence, 
    \begin{align*}
        \dbE\dbE\left[\int_t^{\infty}|\Phi_t(s)\eta|^2ds\Big|\sF_t\right]=\dbE\int_t^{\infty}|Z(s)|^2ds<\infty.
    \end{align*}
    Since $\eta$ is $\sF_t$-measurable and $\Phi_t(s)$ is independent of $\sF_t$ for every $s\geq t$, we obtain
    \begin{align*}
        \int_t^{\infty}\eta^{\top}\dbE[\Phi_t(s)^{\top}\Phi_t(s)]\eta ds=\dbE\left[\int_t^{\infty}|\Phi_t(s)\eta|^2ds\Big|\sF_t\right]<\infty\quad\as
    \end{align*}
     It follows from \autoref{lem:cD-time} that $\eta\in\cD$ almost surely.
    This completes the proof.
\end{proof}

The assumptions in \autoref{thm:stable-nonhomogeneous} that $b$ and $\sigma$ take values in $\cD$ cannot be omitted in general, as demonstrated by the following example.

\begin{example}
    Let $A=1$ and $C=0$.
    Since the solution of the homogeneous system $[A,C]$ is $X(s;x)=e^{s}x$, we have $\cD=\{0\}$.
    Consider the nonhomogeneous system
    \begin{align}
    \label{eq:example-nonhomogeneous}
        \begin{cases}
            dX(s)=[X(s)+b(s)]ds+\sigma(s)dW(s),\\
            X(0)=0.
        \end{cases}
    \end{align}
    (i) Take $b(s)=e^{-s}$ and $\sigma(s)=0$.
    Then $b,\sigma\in L_{\dbF}^2(0,\infty;\dbR)$, with $\sigma$ taking values in $\cD$ and $b$ taking values outside $\cD$.
    The solution of \eqref{eq:example-nonhomogeneous} is $X(s)=\frac{e^s-e^{-s}}{2}$.
    Consequently, $\dbE\int_0^{\infty}|X(s)|^2ds=\infty$.

    \noindent
    (ii) Take $b(s)=0$ and $\sigma(s)=e^{-s}$.
    Then $b,\sigma\in L_{\dbF}^2(0,\infty;\dbR)$, but now $b$ takes values in $\cD$, whereas $\sigma$ takes values outside $\cD$.
    The solution of \eqref{eq:example-nonhomogeneous} is $X(s)=e^s\int_0^se^{-2r}dW(r)$.
    By It\^o's isometry, 
    \begin{align*}
        \dbE|X(s)|^2=e^{2s}\int_0^se^{-4r}dr=\frac{e^{2s}-e^{-2s}}{4}.
    \end{align*}
    Hence, $\dbE\int_0^{\infty}|X(s)|^2ds=\infty$.
    In both cases, the initial state belongs to $\cD$, but the solution is not square-integrable.
\end{example}

However, the conditions that $b$ and $\sigma$ take values in $\cD$ are not necessary for the existence of a square-integrable solution to a particular nonhomogeneous system \eqref{eq:A-C-nonhomogeneous}, as the following example shows.

\begin{example}
    Consider the scalar system $[A,C]$ with $A=C=1$.
    For $H=1$, we have $\cL_{(A,C)}H=3H$ and $\ker H=\{0\}$.
    Hence, \autoref{thm:maximal-stable-subspace-iteration} yields $\cD=\{0\}$.
    Set
    \begin{align*}
        b(s)=(1-2s)e^{-s},\quad\sigma(s)=-se^{-s},\quad s\geq0.
    \end{align*}
    Both $b$ and $\sigma$ belong to $L_{\dbF}^2(0,\infty;\dbR)$, but neither belongs to $L_{\dbF}^2(0,\infty;\cD)$.
    Now consider the nonhomogeneous system 
    \begin{align*}
        \begin{cases}
            dX(s)=[X(s)+(1-2s)e^{-s}]ds+[X(s)-se^{-s}]dW(s),\\
            X(0)=0.
        \end{cases}
    \end{align*}
    The unique solution of the above system is $X(s)=se^{-s}$, which belongs to $L_{\dbF}^2(0,\infty;\dbR)$.
    Thus, the nonhomogeneous system admits a square-integrable solution with zero initial state even though neither $b$ nor $\sigma$ belongs to $L_{\dbF}^2(0,\infty;\cD)$.
\end{example}

\section{Maximal stabilizable subspace}
\label{sec:maximal-stabilizable-subspace}

In this section, we first characterize the maximal stabilizable subspace $\sE$ in terms of a Riccati equation.
We then establish the equivalence between open-loop and closed-loop stabilizability of system $[A,C;B,D]$ from a given initial state.
Finally, we derive a representation of admissible controls for general nonhomogeneous systems.

\ms

Consider the following Riccati equation:
\begin{align}
\label{eq:Riccati}
    \begin{cases}
        \dot P(s)=A^{\top}P(s)+P(s)A+C^{\top}P(s)C+I\\
        \qquad\qquad-[P(s)B+C^{\top}P(s)D][I+D^{\top}P(s)D]^{-1}[B^{\top}P(s)+D^{\top}P(s)C],\\
        P(0)=0.
    \end{cases}
\end{align}
By \cite[Chapter 2]{Sun-Yong2020}, \eqref{eq:Riccati} admits a unique solution $P(\cdot)\in C([0,T];\dbS^n)$ for any $T>0$ and $P(s)\in\dbS_+^n$ for every $s>0$.
Using the Riccati equation \eqref{eq:Riccati}, we obtain the following characterization of $\sE$.

\begin{theorem}
\label{thm:maximal-stabilizable-set}
    Let $P(\cdot)$ be the solution of the Riccati equation \eqref{eq:Riccati}.
    Then the following results hold.
    \begin{enumerate}[(i)]
        \item 
        \begin{align}
        \label{eq:Pi}
            \Pi\triangleq\lim_{s\to\infty}[I+P(s)]^{-1}
        \end{align}
        is well-defined.
        \item The maximal stabilizable subspace can be written in the following form:
        \begin{align*}
        \sE=\left\{x\in\dbR^n:\sup_{s>0}x^{\top}P(s)x<\infty\right\}=\im\Pi.
    \end{align*}
    \end{enumerate}
\end{theorem}

\begin{proof}
For each $T>0$, define 
    \begin{align*}
        V_T(x)\triangleq\inf_{\bar u\in L_{\dbF}^2(0,T;\dbR^m)}\dbE\int_0^T|X(s;x,\bar u)|^2+|\bar u(s)|^2ds.
    \end{align*}
By the classical stochastic linear-quadratic optimal control theory (see, e.g., \cite[Chapter 2]{Sun-Yong2020}), we obtain $V_T(x)=x^{\top}P(T)x$.
Since the running cost is nonnegative, $V_{T_1}(x)\leq V_{T_2}(x)$ whenever $0<T_1\leq T_2$.
Thus $0<P(T_1)\leq P(T_2)$, and consequently
\begin{align*}
    0<[I+P(T_2)]^{-1}\leq[I+P(T_1)]^{-1}\leq I,\quad\forall 0<T_1\leq T_2<\infty.
\end{align*}
Hence, $\Pi:=\lim_{s\to\infty}[I+P(s)]^{-1}$ is well-defined.
This proves (i).
To prove (ii), it suffices to prove the following inclusions:
\begin{align*}
    \sE\subset\left\{x\in\dbR^n:\sup_{s>0}x^{\top}P(s)x<\infty\right\}\subset\im\Pi\subset\sE.
\end{align*}

    Suppose that $x\in\sE$.
    Then there exists $u\in L_{\dbF}^2(0,\infty;\dbR^m)$ such that $X(\cdot;x,u)\in L_{\dbF}^2(0,\infty;\dbR^n)$.
    Hence, for any $T>0$, we have
    \begin{align*}
        x^{\top}P(T)x=V_T(x)\leq\dbE\int_0^{\infty}|X(s;x,u)|^2+|u(s)|^2ds<\infty,
    \end{align*}
    which implies that $\sup_{T>0}x^{\top}P(T)x<\infty$.

    Next, suppose that $\sup_{T>0}x^{\top}P(T)x<\infty$ and set $\Pi_T=[I+P(T)]^{-1}$ and $a_T=\Pi_T^{-\frac{1}{2}}x$.
    Then
    \begin{align*}
        \sup_{T>0}|a_T|^2=\sup_{T>0}x^{\top}\Pi_T^{-1}x=|x|^2+\sup_{T>0}x^{\top}P(T)x<\infty,
    \end{align*}
    which implies that there exist $a\in\dbR^n$ and a sequence $T_k\to\infty$ such that $a_{T_k}\to a$.
    Note that $x=\Pi_{T_k}^{\frac{1}{2}}a_{T_k}$ for any $k\in\dbN_+$.
    Hence, 
    \begin{align*}
        x=\lim_{k\to\infty}\Pi_{T_k}^{\frac{1}{2}}a_{T_k}=\Pi^{\frac{1}{2}}a\in\im\Pi^{\frac{1}{2}}.
    \end{align*}
    Since $\Pi$ is symmetric and positive semidefinite, $\im\Pi^{\frac{1}{2}}=\im\Pi$.
    Hence, $x\in\im\Pi$.

    Suppose that $x\in\im\Pi$.
    Then there exists $y\in\dbR^n$ such that $x=\Pi y$.
    Denote $Q_N:=[I+P(N)]^{-1}$ and $x_N:=Q_Ny$ for any $N\in\dbN_+$.
    Then 
    \begin{align*}
        V_N(x_N)=x_N^{\top}P(N)x_N=y^{\top}Q_NP(N)Q_Ny=y^{\top}(Q_N-Q_N^2)y\leq|y|^2.
    \end{align*}
    For each $N\in\dbN_+$, let $u_N\in L_{\dbF}^2(0,N;\dbR^m)$ be the optimal control for the finite-horizon problem defined by $V_N(x_N)$.
    Then 
    \begin{align}
    \label{eq:bounded-integral}
        \dbE\int_0^N|X(s;x_N,u_N)|^2+|u_N(s)|^2ds=V_N(x_N)\leq|y|^2,\quad\forall N\in\dbN_+.
    \end{align}
    Define
    \begin{align*}
            \wt u_{N}(s)=
        \begin{cases}
            u_N(s),\quad 0\leq s\leq N,\\
            0,\quad s>N.
        \end{cases}
    \end{align*}
    Then by \eqref{eq:bounded-integral}, $\{\wt u_N\}_{N\in\dbN_+}$ is bounded in the Hilbert space $L_{\dbF}^2(0,\infty;\dbR^m)$.
    Hence, there exist a subsequence $\{\wt u_{N_k}\}_{k\geq1}$ and $u\in L_{\dbF}^2(0,\infty;\dbR^m)$ such that $\wt u_{N_k}\rightharpoonup u$ in $L_{\dbF}^2(0,\infty;\dbR^m)$, where $\rightharpoonup$ denotes weak convergence.
    Let $X(\cdot)=X(\cdot;x,u)$ and $X_{N_k}(\cdot)=X(\cdot;x_{N_k},\wt u_{N_k})$.
    For any fixed $T>0$, the standard $L^2$-estimate for linear SDEs shows that the map $(x,u)\mapsto X(\cdot;x,u)$ on $[0,T]$ is bounded and linear.
    Since $x_{N_k}\to x$ in $\dbR^n$ and $\wt u_{N_k}\rightharpoonup u$ in $L_{\dbF}^2(0,T;\dbR^m)$, the weak continuity of bounded linear operators yields $X_{N_k}(\cdot)\rightharpoonup X(\cdot)$ in $L_{\dbF}^2(0,T;\dbR^n)$.
    Since $N_k\geq T$ for all sufficiently large $k$, weak lower semicontinuity in the product space and \eqref{eq:bounded-integral} give
    \begin{align*}
        \dbE\int_0^T|X(s)|^2+|u(s)|^2ds\leq\liminf_{k\to\infty}\dbE\int_0^T|X_{N_k}(s)|^2+|\wt u_{N_k}(s)|^2ds\leq|y|^2.
    \end{align*}
    Letting $T\to\infty$ and applying the monotone convergence theorem, we obtain
    \begin{align*}
        \dbE\int_0^{\infty}|X(s)|^2+|u(s)|^2ds\leq|y|^2<\infty.
    \end{align*}
    Hence, $x\in\sE$.
    This completes the proof.
\end{proof}

By \cite[Theorem 3.3.5]{Sun-Yong2020}, system $[A,C;B,D]$ is $L^2$-stabilizable if and only if $P(s)$ converges to a finite matrix as $s\to\infty$.
Even when this limit does not exist, \autoref{thm:maximal-stabilizable-set} ensures that $[I+P(s)]^{-1}$ converges and that its limit determines the maximal stabilizable subspace $\sE$.
The following example illustrates this situation.

\begin{example}
    Let
    \begin{align*}
        A=-\frac{1}{2}I_2,\quad B=\begin{pmatrix}1\\0\end{pmatrix},\quad C=I_2,\quad D=\begin{pmatrix}0\\0\end{pmatrix}.
    \end{align*}
    The Riccati equation \eqref{eq:Riccati} becomes
    $$\dot P=I_2-PBB^{\top}P,\quad P(0)=0,$$
    whose solution is
    \begin{align*}
        P(s)=\begin{pmatrix}\frac{e^{2s}-1}{e^{2s}+1}&0\\0&s\end{pmatrix}.
    \end{align*}
    Then $P(s)$ has no finite limit as $s\to\infty$.
    However,
    \begin{align*}
        [I_2+P(s)]^{-1}=
        \begin{pmatrix}
            \frac{1+e^{-2s}}{2}&0\\
            0&\frac{1}{1+s}
        \end{pmatrix}
        \to
        \begin{pmatrix}
            \frac{1}{2}&0\\
            0&0
        \end{pmatrix}
        =\Pi.
    \end{align*}
    Therefore, by \autoref{thm:maximal-stabilizable-set},
    \begin{align*}
        \sE=\im\Pi=\Span\left\{
        \begin{pmatrix}
            1\\0
        \end{pmatrix}\right\}.
    \end{align*}
\end{example}

We next show that the state trajectory of system $[A,C;B,D]$ corresponding to any admissible control takes values in $\sE$.

\begin{lemma}
\label{lem:invariant}
    Let $t\geq0$, $\eta\in L_{\cF_t}^2(\Omega;\dbR^n)$, and $u\in L_{\dbF}^2(t,\infty;\dbR^m)$.
    Suppose that $X(\cdot;t,\eta,u)\in L_{\dbF}^2(t,\infty;\dbR^n)$.
    Then 
    \begin{align*}
        X(s;t,\eta,u)\in\sE\quad\as,\quad\forall s\geq t.
    \end{align*}
    In particular, $\eta\in\sE$ almost surely.
\end{lemma}

\begin{proof}
    Let $P(\cdot)$ be the solution of the Riccati equation \eqref{eq:Riccati}.
    Recall that $P(\cdot)$ is nonnegative and nondecreasing, and \autoref{thm:maximal-stabilizable-set} gives
    \begin{align*}
        \sE=\left\{x\in\dbR^n:\sup_{\tau>0}x^{\top}P(\tau)x<\infty\right\}.
    \end{align*}
    Fix $t\leq s<T$.
    For $r\in[s,T]$, define
    \begin{align*}
        Q(r)=P(T-r),\quad R(r)=I_m+D^{\top}Q(r)D,\quad S(r)=B^{\top}Q(r)+D^{\top}Q(r)C.
    \end{align*}
    Then $Q(s)=P(T-s)$, $Q(T)=0$, $R(r)\geq I_m$, and 
    \begin{align*}
        \dot Q(r)+A^{\top}Q(r)+Q(r)A+C^{\top}Q(r)C+I-S(r)^{\top}R(r)^{-1}S(r)=0.
    \end{align*}
    Denote $X(\cdot;t,\eta,u)$ by $X(\cdot)$.
    Applying It\^o's formula to $X(\cdot)^{\top}Q(\cdot)X(\cdot)$ and completing the square, we obtain 
    \begin{align*}
        d(X^{\top}QX)=[-|X|^2-|u|^2+(u+R^{-1}S X)^{\top}R(u+R^{-1}S X)]dr+2X^{\top}Q(CX+Du)dW.
    \end{align*}
    By the standard estimates for $X$, the boundedness of $Q(\cdot)$ on $[s,T]$, and the Cauchy-Schwarz inequality,
    \begin{align*}
        \dbE\left(\int_s^T|X^{\top}Q(CX+Du)|^2dr\right)^{\frac{1}{2}}\leq K\left(\dbE\sup_{s\leq r\leq T}|X(r)|^2\right)^{\frac{1}{2}}\left(\dbE\int_s^T|X|^2+|u|^2dr\right)^{\frac{1}{2}}<\infty.
    \end{align*}
    Hence, 
    \begin{align*}
        \int_s^rX(\tau)^{\top}Q(\tau)[CX(\tau)+Du(\tau)]dW(\tau),\quad r\in[s,T],
    \end{align*}
    is a martingale.
    Integrating the It\^o identity over $[s,T]$ and taking conditional expectations with respect to $\cF_s$, we obtain
    \begin{align*}
        X(s)^{\top}P(T-s)X(s)\leq\dbE\left[\int_s^T|X|^2+|u|^2dr\Big|\cF_s\right]\leq\dbE\left[\int_s^{\infty}|X|^2+|u|^2dr\Big|\cF_s\right].
    \end{align*}
    Since 
    \begin{align*}
        \dbE\dbE\left[\int_s^{\infty}|X(r)|^2+|u(r)|^2dr\Big|\cF_s\right]=\dbE\int_s^{\infty}|X(r)|^2+|u(r)|^2dr<\infty,
    \end{align*}
    taking $T=s+k$, $k\in\dbN_+$, and using the monotonicity of $P(\cdot)$, we obtain 
    \begin{align*}
        \sup_{\tau>0}X(s)^{\top}P(\tau)X(s)=\sup_{T>s}X(s)^{\top}P(T-s)X(s)<\infty,\quad\as
    \end{align*}
    By \autoref{thm:maximal-stabilizable-set}, $X(s)\in\sE$ almost surely.
    Since $s\geq t$ is arbitrary, the desired conclusion follows.
\end{proof}

Using \autoref{lem:invariant}, we next construct a reduced $L^2$-stabilizable system and show how its stabilizers yield stabilizers of system $[A,C;B,D]$ from any $x\in\sE$.

\begin{theorem}
\label{thm:reduced-system}
    Suppose that $0<r\triangleq\dim\sE<n$ and let $V=(V_1,V_2)\in\dbR^{n\times n}$ be an orthogonal matrix with $\im V_1=\sE$, where $V_1\in\dbR^{n\times r}$ and $V_2\in\dbR^{n\times(n-r)}$.
    Let
\begin{align*}
    \begin{cases}
         \dbA=V_1^{\top}(AV_1+B\G),\quad\dbB=V_1^{\top}BN,\quad\dbC=V_1^{\top}(CV_1+D\G),\quad\dbD=V_1^{\top}DN,\\
         \G=-G^{\dagger}H,\quad N=I_m-G^{\dagger}G,\quad G=(B^{\top}V_2,D^{\top}V_2)^{\top},\quad H=(A^{\top}V_2,C^{\top}V_2)^{\top}V_1.
    \end{cases}
\end{align*}

    (i) The reduced system 
    \begin{align}
    \label{eq:reduced-system}
        \begin{cases}
            d\eta(s)=[\dbA\eta(s)+\dbB v(s)]ds+[\dbC\eta(s)+\dbD v(s)]dW(s),\\
            \eta(0)=\eta_0\in\dbR^r
        \end{cases}
    \end{align}
    is $L^2$-stabilizable.
    Consequently, 
    \begin{align}
    \label{eq:reduced-stabilizer}
        \bm{\Theta}\triangleq-(I+\dbD^{\top}\wh P\dbD)^{-1}(\dbB^{\top}\wh P+\dbD^{\top}\wh P\dbC)
    \end{align}
    is a stabilizer of system \eqref{eq:reduced-system}, where $\wh P\in\dbS_+^r$ is a solution of the algebraic Riccati equation
    \begin{align*}
        \wh P\dbA+\dbA^{\top}\wh P+\dbC^{\top}\wh P\dbC+I-(\wh P\dbB+\dbC^{\top}\wh P\dbD)(I+\dbD^{\top}\wh P\dbD)^{-1}(\dbB^{\top}\wh P+\dbD^{\top}\wh P\dbC)=0.
    \end{align*}

    (ii) Suppose that $\bm{\Theta}$ is a stabilizer of system \eqref{eq:reduced-system}.
Then 
\begin{align}
\label{eq:stabilizer}
    \Theta\triangleq(\G+N\bm{\Theta})V_1^{\top}
\end{align}
is a stabilizer of system \eqref{eq:system} from any $x\in\sE$.
\end{theorem}

\begin{proof}
    (i) Fix any $\eta_0\in\dbR^r$.
    Let $x=V_1\eta_0\in\sE$.
    By the definition of $\sE$, there exists $u\in L_{\dbF}^2(0,\infty;\dbR^m)$ such that $X(\cdot)\triangleq X(\cdot;x,u)\in L_{\dbF}^2(0,\infty;\dbR^n)$.
    By \autoref{lem:invariant}, 
    \begin{align*}
        X(s)\in\sE=\im V_1\quad\as,\quad\forall s\geq0.
    \end{align*}
    Set $\eta=V_1^{\top}X$.
    Then $\eta\in L_{\dbF}^2(0,\infty;\dbR^r)$, $X=V_1\eta$, and $\eta(0)=\eta_0$.
    Since $V_2^{\top}X\equiv0$, we have
    \begin{align*}
        0=d(V_2^{\top}X)=(V_2^{\top}AV_1\eta+V_2^{\top}Bu)ds+(V_2^{\top}CV_1\eta+V_2^{\top}Du)dW.
    \end{align*}
    By the uniqueness of the semimartingale decomposition,
    \begin{align}
    \label{eq:u-eta}
        H\eta(s)+Gu(s)=0,\quad ds\otimes d\dbP\text{-}\ae
    \end{align}
    Then 
    \begin{align*}
        u=-G^{\dagger}H\eta+(I-G^{\dagger}G)u=\G\eta+Nu.
    \end{align*}
    Multiplying \eqref{eq:system} by $V_1^{\top}$ and substituting the preceding expression for $u$, we obtain
    \begin{align*}
        d\eta&=V_1^{\top}[AV_1\eta+B(\G\eta+Nu)]ds+V_1^{\top}[CV_1\eta+D(\G\eta+Nu)]dW\\
        &=(\dbA\eta+\dbB u)ds+(\dbC\eta+\dbD u)dW.
    \end{align*}
    Thus, $v=u$ is an admissible control for the reduced system \eqref{eq:reduced-system} from $\eta_0$.
    Since $\eta_0\in\dbR^r$ is arbitrary, system \eqref{eq:reduced-system} is $L^2$-stabilizable by \cite[Theorem 3.3.5]{Sun-Yong2020}.
    The same theorem also guarantees the existence of a positive definite solution $\wh P$ to the algebraic Riccati equation and shows that $\bm{\Theta}$ defined by \eqref{eq:reduced-stabilizer} is a stabilizer of system \eqref{eq:reduced-system}.
    This proves (i).

    (ii) For any $x\in\sE$, there exists $\eta_0\in\dbR^r$ such that $x=V_1\eta_0$.
    Let $u$ and $\eta$ be the same processes as in (i).
    Then \eqref{eq:u-eta} holds.
    Let $Q=I-GG^{\dagger}$.
    Since $QG=0$, \eqref{eq:u-eta} implies that
    \begin{align*}
        QH\eta(s)=0,\quad ds\otimes d\dbP\text{-}\ae
    \end{align*}
    By continuity of $\eta$, this identity also holds at $s=0$, so $QH\eta_0=0$.
    Since $\eta_0\in\dbR^r$ is arbitrary, $QH=0$.
    Therefore,
    \begin{align*}
        G\G=-GG^{\dagger}H=-H,\quad GN=0,
    \end{align*}
    which implies that 
    \begin{align*}
            V_2^{\top}(AV_1+B\G)=0,\quad
            V_2^{\top}(CV_1+D\G)=0,\quad
            V_2^{\top}BN=0,\quad
            V_2^{\top}DN=0.
    \end{align*}
    Thus $\im(AV_1+B\G),\im(CV_1+D\G),\im(BN),\im(DN)\subset\im V_1$ and then
    \begin{align*}
        V_1\dbA=AV_1+B\G,\quad V_1\dbC=CV_1+D\G,\quad V_1\dbB=BN,\quad V_1\dbD=DN.
    \end{align*}
    Hence,
    \begin{align}
    \label{eq:coefficient}
    \begin{split}
        &(A+B\Theta)V_1=AV_1+B(\G+N\bm{\Theta})=V_1(\dbA+\dbB\bm{\Theta}),\\
        &(C+D\Theta)V_1=CV_1+D(\G+N\bm{\Theta})=V_1(\dbC+\dbD\bm{\Theta}).
    \end{split}
    \end{align}
    Now let $\eta_{\bm{\Theta}}(\cdot)\in L_{\dbF}^2(0,\infty;\dbR^r)$ be the solution of the closed-loop system
    \begin{align*}
        \begin{cases}
            d\eta_{\bm{\Theta}}(s)=(\dbA+\dbB\bm{\Theta})\eta_{\bm{\Theta}}(s) ds+(\dbC+\dbD\bm{\Theta})\eta_{\bm{\Theta}}(s)dW(s),\\
            \eta_{\bm{\Theta}}(0)=\eta_0.
        \end{cases}
    \end{align*}
    Set $X_{\Theta}=V_1\eta_{\bm{\Theta}}\in L_{\dbF}^2(0,\infty;\dbR^n)$.
    Then, by \eqref{eq:coefficient}, $X_{\Theta}$ satisfies \eqref{eq:closed-loop-system}.
    This proves (ii).
\end{proof}

Using \autoref{thm:reduced-system}, we now establish the equivalence between open-loop and closed-loop $L^2$-stabilizability of system $[A,C;B,D]$ from a given initial state.
For any $\Theta\in\dbR^{m\times n}$, let 
\begin{align*}
    A_{\Theta}=A+B\Theta,\quad C_{\Theta}=C+D\Theta.
\end{align*}
Denote by $\cD(\Theta)$ the maximal stable subspace of the closed-loop system $[A_{\Theta},C_{\Theta}]$, namely,
\begin{align*}
    \cD(\Theta)\triangleq\cD[A_{\Theta},C_{\Theta}]=\left\{x\in\dbR^n:\dbE\int_0^{\infty}|X_{\Theta}(s;x)|^2ds<\infty\right\}.
\end{align*}

\begin{theorem}
\label{thm:point-open-closed-loop-equivalent}
    For any $\Theta\in\dbR^{m\times n}$, $\cD(\Theta)\subset\sE$.
    Moreover, there exists $\Theta^*\in\dbR^{m\times n}$ such that $\cD(\Theta^*)=\sE$.
    Consequently, for any $x\in\dbR^n$, system $[A,C;B,D]$ is open-loop $L^2$-stabilizable from $x$ if and only if it is closed-loop $L^2$-stabilizable from $x$.
\end{theorem}

\begin{proof}
    For any $\Theta\in\dbR^{m\times n}$ and $x\in\cD(\Theta)$, the control $u=\Theta X_{\Theta}(\cdot;x)$ is admissible from $x$.
    Hence $x\in\sE$, and then $\cD(\Theta)\subset\sE$.
    This proves the first assertion.
    Let $r=\dim\sE$.
    If $r=0$, then $\sE=\{0\}$, which implies that
    \begin{align*}
        \cD(\Theta)=\{0\}=\sE,\quad\forall\Theta\in\dbR^{m\times n}.
    \end{align*}
    If $r=n$, every initial state admits an admissible control.
    Thus, by \cite[Theorem 3.3.5]{Sun-Yong2020}, system $[A,C;B,D]$ admits a stabilizer $\Theta^*$, and consequently 
    \begin{align*}
        \cD(\Theta^*)=\dbR^n=\sE.
    \end{align*}
    If $0<r<n$, let $\Theta^*$ be the matrix defined by \eqref{eq:stabilizer}. 
    By \autoref{thm:reduced-system} (ii), $\sE\subset\cD(\Theta^*)$.
    This completes the proof.
\end{proof}

\autoref{thm:point-open-closed-loop-equivalent} also shows that there exists a common stabilizer $\Theta$ of system $[A,C;B,D]$ from every $x\in\sE$.
Based on this result, we now study the admissible controls of the nonhomogeneous system \eqref{eq:general-system}.
For simplicity, denote by $\cU(t,\eta,b,\sigma)$ the set of all admissible controls of system \eqref{eq:general-system} for the initial pair $(t,\eta)$, namely,
\begin{align*}
    \cU(t,\eta,b,\sigma)=\{u\in L_{\dbF}^2(t,\infty;\dbR^m):X(\cdot;t,\eta,u,b,\sigma)\in L_{\dbF}^2(t,\infty;\dbR^n)\}.
\end{align*}

\begin{theorem}
\label{thm:nonhomogeneous-stabilizable}
    Let $t\geq0$, $\eta\in L_{\sF_t}^2(\Omega;\dbR^n)$, and $b,\sigma\in L_{\dbF}^2(t,\infty;\sE)$.
    Then $\cU(t,\eta,b,\sigma)\neq\emptyset$ if and only if $\eta\in\sE$ almost surely.
In this case, 
\begin{align*}
    \cU(t,\eta,b,\sigma)=\{\Theta X_{\Theta}^v+v:v\in L_{\dbF}^2(t,\infty;\cK)\},
\end{align*}
where $\Theta\in\dbR^{m\times n}$ is a common stabilizer of system $[A,C;B,D]$ from all $x\in\sE$, $X_{\Theta}^v(\cdot)$ is the unique solution of 
\begin{align}
\label{eq:closed-loop-system-general}
    \begin{cases}
        dX_{\Theta}^v=(A_{\Theta}X_{\Theta}^v+Bv+b)ds+(C_{\Theta}X_{\Theta}^v+Dv+\sigma)dW,\\
            X_{\Theta}^v(t)=\eta,
    \end{cases}
\end{align}
and 
\begin{align*}
    \cK=\{a\in\dbR^m:Ba\in\sE,Da\in\sE\}.
\end{align*}
\end{theorem}

\begin{proof}
    Sufficiency.
    Suppose that $\eta\in\sE$ almost surely.
    For any $v\in L_{\dbF}^2(t,\infty;\cK)$, we have
    \begin{align*}
        Bv+b,Dv+\sigma\in L_{\dbF}^2(t,\infty;\sE).
    \end{align*}
    By \autoref{thm:stable-nonhomogeneous}, we obtain $X_{\Theta}^v(\cdot)\in L_{\dbF}^2(t,\infty;\dbR^n)$.
    Consequently, $u\triangleq\Theta X_{\Theta}^v+v\in L_{\dbF}^2(t,\infty;\dbR^m)$. 
    Substituting $u$ into \eqref{eq:general-system} shows that $X(\cdot;t,\eta,u,b,\sigma)$ coincides with $X_{\Theta}^v(\cdot)$.
    Hence, $\cU(t,\eta,b,\sigma)\neq\emptyset$ and 
    \begin{align*}
        \{\Theta X_{\Theta}^v+v:v\in L_{\dbF}^2(t,\infty;\cK)\}\subset\cU(t,\eta,b,\sigma).
    \end{align*}

    Necessity.
    Suppose that $u\in\cU(t,\eta,b,\sigma)$. 
    Then $X(\cdot)\triangleq X(\cdot;t,\eta,u,b,\sigma)\in L_{\dbF}^2(t,\infty;\dbR^n)$.
    Let $\bar X(\cdot)$ solve the SDE
    \begin{align*}
    \begin{cases}
        d\bar X=(A_{\Theta}\bar X+b)ds+(C_{\Theta}\bar X+\sigma)dW,\\
        \bar X(t)=0,
    \end{cases}
    \end{align*}
    and set $\bar u(\cdot)=\Theta\bar X(\cdot)$.
    By \autoref{thm:stable-nonhomogeneous}, $\bar X(\cdot)\in L_{\dbF}^2(t,\infty;\dbR^n)$, $\bar u\in L_{\dbF}^2(t,\infty;\dbR^m)$, and $\bar X(s)\in\sE$ almost surely for all $s\geq t$.
    Let 
    \begin{align*}
        Y(\cdot)=X(\cdot)-\bar X(\cdot)\in L_{\dbF}^2(t,\infty;\dbR^n),\quad w(\cdot)=u(\cdot)-\bar u(\cdot)\in L_{\dbF}^2(t,\infty;\dbR^m).
    \end{align*}
    Then $Y(\cdot)$ and $w(\cdot)$ satisfy the SDE
    \begin{align*}
        \begin{cases}
            dY=(AY+Bw)ds+(CY+Dw)dW,\\
            Y(t)=\eta.
        \end{cases}
    \end{align*}
    By \autoref{lem:invariant}, $Y(s)\in\sE$ almost surely for every $s\geq t$.
    In particular, $\eta=Y(t)\in\sE$ almost surely.
    Moreover,
    \begin{align*}
        X(s)=Y(s)+\bar X(s)\in\sE\quad\as,\quad\forall s\geq t.
    \end{align*}
    It remains to show that 
    \begin{align*}
        \cU(t,\eta,b,\sigma)\subset\{\Theta X_{\Theta}^v+v:v\in L_{\dbF}^2(t,\infty;\cK)\}.
    \end{align*}
    Define $v(\cdot)\triangleq u(\cdot)-\Theta X(\cdot)$.
    Then $v(\cdot)\in L_{\dbF}^2(t,\infty;\dbR^m)$, and $X(\cdot)$ satisfies the SDE 
    \begin{align*}
        dX=(A_{\Theta}X+Bv+b)ds+(C_{\Theta}X+Dv+\sigma)dW.
    \end{align*}
    By \autoref{thm:point-open-closed-loop-equivalent}, $\cD(\Theta)=\sE$.
    Then $\sE$ is invariant under both $A_{\Theta}$ and $C_{\Theta}$ by \autoref{thm:reduced-stable}.
    Let $\pi$ denote the orthogonal projection onto $\sE$.
    Since $X$ takes values in $\sE$, the invariance of $\sE$ and the assumptions on $b,\sigma$ imply
    \begin{align*}
        0=d[(I-\pi)X]=(I-\pi)Bvds+(I-\pi)DvdW.
    \end{align*}
    By the uniqueness of the semimartingale decomposition,
    \begin{align*}
        (I-\pi)Bv=0,\quad(I-\pi)Dv=0,\quad ds\otimes d\dbP\text{-}\ae
    \end{align*}
    Consequently, $v\in L_{\dbF}^2(t,\infty;\cK)$.
    Uniqueness of solutions now yields $X(\cdot)=X_{\Theta}^v(\cdot)$, and therefore $u=\Theta X_{\Theta}^v+v$.
    This completes the proof.
\end{proof}

\begin{remark}
    The set $\cK$ is a linear subspace of $\dbR^m$.
    Suppose that $0<\dim\sE<n$, and let $V_2,G,N$ be as in \autoref{thm:reduced-system}.
    Since the columns of $V_2$ form an orthonormal basis of $\sE^{\perp}$, for any $a\in\dbR^m$,
    \begin{align*}
        a\in\cK\iff
        \begin{cases}
            V_2^{\top}Ba=0,\\ V_2^{\top}Da=0,
        \end{cases}\iff Ga=0.
    \end{align*}
    Since $N=I-G^{\dagger}G$ is the orthogonal projection onto $\ker G$, we obtain
    \begin{align*}
        \cK=\ker G=\im N.
    \end{align*}
\end{remark}

\section{Computation of the maximal stabilizable subspace}
\label{sec:compute-maximal-stabilizable-subspace}

\autoref{thm:maximal-stabilizable-set} characterizes the maximal stabilizable subspace $\sE$ in terms of the solution of the Riccati equation \eqref{eq:Riccati}.
However, obtaining an explicit solution to this equation is generally difficult. 
In this section, we develop two alternative methods for determining $\sE$, based on dimension reduction and semidefinite programming, respectively.

\ms

We first establish a criterion for the $L^2$-stabilizability of system $[A,C;B,D]$.
To this end, define the linear operator $\cM:\dbS^n\to\dbS^{n+m}$ by 
\begin{align}
\label{eq:cM}
    \cM(H)\triangleq\begin{pmatrix}
            A^{\top}H+HA+C^{\top}HC&HB+C^{\top}HD\\
            B^{\top}H+D^{\top}HC&D^{\top}HD
        \end{pmatrix},\quad\forall H\in\dbS^n.
\end{align}
The following proposition relates the maximal stabilizable subspace $\sE$ to the kernels of positive semidefinite solutions of the inequality $\cM(H)\geq0$.

\begin{proposition}
\label{prop:trajectory}
    Suppose that $H\in\bar\dbS_+^n$ and $\cM(H)\geq0$.
    Let $x\in\sE$, and let $u(\cdot)$ be an admissible control from $x$.
    Then 
    \begin{align*}
        X(s;x,u)\in\ker H\quad\as,\quad\forall s\geq0.
    \end{align*}
    Consequently, $\sE\subset\ker H$.
\end{proposition}

\begin{proof}
    Denote $X(\cdot;x,u)$ by $X(\cdot)$.
    Applying It\^o's formula to $\lan HX(\cdot),X(\cdot)\ran$ and taking expectations, we obtain
    \begin{align*}
        \dbE\lan HX(t),X(t)\ran=\lan Hx,x\ran+\dbE\int_0^t\left\lan\cM(H)
        \begin{pmatrix}
            X(s)\\u(s)
        \end{pmatrix},
        \begin{pmatrix}
            X(s)\\u(s)
        \end{pmatrix}\right\ran ds.
    \end{align*}
    Since $H\geq0$ and $\cM(H)\geq0$, the function $t\mapsto\dbE\lan HX(t),X(t)\ran$ is nonnegative and nondecreasing.
    On the other hand, 
    \begin{align*}
        \int_0^{\infty}\dbE\lan HX(s),X(s)\ran ds\leq|H|\dbE\int_0^{\infty}|X(s)|^2ds<\infty.
    \end{align*}
    Consequently,
    \begin{align*}
        \dbE|H^{\frac{1}{2}}X(s)|^2=\dbE\lan HX(s),X(s)\ran=0,\quad\forall s\geq0,
    \end{align*}
    which implies that 
    \begin{align*}
        HX(s)=0\quad\as,\quad\forall s\geq0.
    \end{align*}
    In particular, $x=X(0)\in\ker H$.
    Hence, $\sE\subset\ker H$.
    This completes the proof.
\end{proof}

By \autoref{prop:trajectory}, if system $[A,C;B,D]$ is $L^2$-stabilizable, then $H=0$ is the only positive semidefinite solution of $\cM(H)\geq0$.
The following theorem shows that this condition is also sufficient.

\begin{theorem}
\label{thm:stabilizable-Hautus}
    System $[A,C;B,D]$ is $L^2$-stabilizable if and only if 
    \begin{align*}
      H\in\bar\dbS_+^n,\quad\cM(H)\geq0\quad\implies\quad H=0.
    \end{align*}
\end{theorem}

\begin{proof}
    The necessity follows immediately from \autoref{prop:trajectory}.
    To prove the sufficiency, suppose, to the contrary, that system $[A,C;B,D]$ is not $L^2$-stabilizable.
    Let $P(\cdot)$ be the solution of \eqref{eq:Riccati}.
    Then $P(\cdot)$ is nonnegative and nondecreasing.
    Thus,
    \begin{align*}
        P(s)\geq0,\quad\dot P(s)\geq0,\quad\forall s\geq0.
    \end{align*}
    For simplicity, set 
    \begin{align*}
        R(s)=I+D^{\top}P(s)D,\quad S(s)=B^{\top}P(s)+D^{\top}P(s)C.
    \end{align*}
    Then 
    \begin{align}
    \label{eq:cM-Riccati}
        \cM(P(s))+I=
        \begin{pmatrix}
            \dot P(s)+S(s)^{\top}R(s)^{-1}S(s)&S(s)^{\top}\\
            S(s)&R(s)
        \end{pmatrix}
        \geq0,\quad\forall s\geq0.
    \end{align}
    On the other hand, since $\sE\neq\dbR^n$, by \autoref{thm:maximal-stabilizable-set} (ii) and the monotonicity of $P(\cdot)$, there exists an $x\in\dbR^n\setminus\sE$ with $|x|=1$ such that 
    \begin{align*}
       \lim_{s\to\infty}\tr P(s)= \lim_{s\to\infty}|x|^2\tr P(s)\geq\lim_{s\to\infty}x^{\top}P(s)x=\infty.
    \end{align*}
    Note that, for every $s>0$, $\frac{P(s)}{\tr P(s)}$ belongs to $\{H\in\bar\dbS_+^n:\tr H=1\}$, which is a compact set.
    Then there exists a sequence $s_k\to\infty$ such that 
    \begin{align*}
        \lim_{k\to\infty}\frac{P(s_k)}{\tr P(s_k)}=H,\quad H\in\bar\dbS_+^n,\quad\tr H=1.
    \end{align*}
    Therefore, by \eqref{eq:cM-Riccati} and the linearity of $\cM$, we have
    \begin{align*}
        \cM\left(\frac{P(s_k)}{\tr P(s_k)}\right)+\frac{I}{\tr P(s_k)}\geq0.
    \end{align*}
    Letting $k\to\infty$, we obtain $\cM(H)\geq0$.
    Hence, $H=0$ by assumption, which contradicts $\tr H=1$.
    This completes the proof.
\end{proof}

\subsection{Dimension reduction}
\label{subsection:dimension reduction}

We now present a method for computing the maximal stabilizable subspace $\sE$ by dimension reduction.
Define 
\begin{align*}
    \sH=\{H\in\bar\dbS_+^n\setminus\{0\}:\cM(H)\geq0\}.
\end{align*}
By \autoref{thm:stabilizable-Hautus}, $\sE=\dbR^n$ if and only if $\sH=\emptyset$.
Suppose that $\sH\neq\emptyset$ and fix any $H\in\sH$.
By \autoref{prop:trajectory}, $\sE\subset\ker H\subsetneq\dbR^n$.
To reduce the dimension of system $[A,C;B,D]$, we seek a subspace $\cV$ of $\ker H$ containing $\sE$ such that $\cV$ is $[A+B\Theta,C+D\Theta]$-invariant for some $\Theta\in\dbR^{m\times n}$.
By \autoref{lem:A-C-invariant}, this requires that both the drift and diffusion terms of the closed-loop system take values in $\cV$.
Taking $a=\Theta x$, we are thus led to the following condition:
\begin{align}
\label{eq:ABCD-cV}
    \forall x\in\cV,\quad\exists a\in\dbR^m\quad\text{ such that }\quad Ax+Ba,\quad Cx+Da\in\cV.
\end{align}
To find such a subspace $\cV$, we define a sequence of subspaces $\{\cV_i\}_{i\geq0}$ recursively by 
\begin{align}
\label{eq:cV}
    \begin{cases}
        \cV_0=\ker H,\\
    \cV_{i+1}=\{x\in\cV_i:\exists a\in\dbR^m\text{ such that }Ax+Ba,Cx+Da\in\cV_i\},\quad i\geq0.
    \end{cases}
\end{align}
The following lemma shows that the above sequence yields the largest subspace of $\ker H$ satisfying \eqref{eq:ABCD-cV} in finitely many steps and provides an explicit formula for computing $\cV_{i+1}$ from $\cV_i$.

\begin{lemma}
\label{lem:cV}
    Let $H\in\sH$ and let $\{\cV_i\}_{i\geq0}$ be defined by \eqref{eq:cV}.
    Then the following statements hold.
    \begin{enumerate}[(i)]
        \item For each $i\geq0$ with $r_i\triangleq\dim\cV_i>0$, let $N_i\in\dbR^{n\times r_i}$ have orthonormal columns spanning $\cV_i$, and set
        \begin{align*}
    Q_i=I_n-N_iN_i^{\top},\quad F_i=
    \begin{pmatrix}
        Q_iAN_i\\Q_iCN_i
    \end{pmatrix},\quad
    G_i=
    \begin{pmatrix}
        Q_iB\\Q_iD
    \end{pmatrix}.
\end{align*}
Then
\begin{align}
\label{eq:cV-representation}
    \cV_{i+1}=N_i\ker[(I-G_iG_i^{\dagger})F_i].
\end{align}
        \item There exists a nonnegative integer $k\leq n-1$ such that 
    \begin{align*}
        \cV\triangleq\cV_k=\cV_j,\quad\forall j\geq k.
    \end{align*}
    Moreover,
    \begin{align*}
        \sE\subset\cV\subset\ker H.
    \end{align*}
        \item $\cV$ is the largest subspace of $\ker H$ satisfying \eqref{eq:ABCD-cV}.
    \end{enumerate}
\end{lemma}

\begin{proof}
    Fix $i\geq0$ with $r_i>0$.
    For any $x\in\cV_i$, there exists a unique $y\in\dbR^{r_i}$ such that $x=N_iy$.
    Since $Q_i$ is the orthogonal projection onto $\cV_i^{\perp}$, we have $\ker Q_i=\cV_i$.
    Thus, $x\in\cV_{i+1}$ if and only if there exists an $a\in\dbR^m$ such that 
    \begin{align*}
        Q_i(Ax+Ba)=0,\quad Q_i(Cx+Da)=0.
    \end{align*}
    By the definitions of $F_i$ and $G_i$, we have
    \begin{align*}
        \begin{pmatrix}
            Q_i(Ax+Ba)\\Q_i(Cx+Da)
        \end{pmatrix}
        =
        \begin{pmatrix}
            Q_iAN_i\\Q_iCN_i
        \end{pmatrix}y+
        \begin{pmatrix}
            Q_iB\\Q_iD
        \end{pmatrix}a
        =F_iy+G_ia.
    \end{align*}
    Hence, $x\in\cV_{i+1}$ if and only if the equation $F_iy+G_ia=0$ admits a solution $a\in\dbR^m$, or equivalently, $F_iy\in\im G_i$.
    Since $G_iG_i^{\dagger}$ is the orthogonal projection onto $\im G_i$, $x\in\cV_{i+1}$ is equivalent to $(I-G_iG_i^{\dagger})F_iy=0$.
    Consequently, \eqref{eq:cV-representation} holds.
    This proves (i).
    
    By \eqref{eq:cV}, we obtain 
    \begin{align*}
        \ker H=\cV_0\supset\cV_1\supset\cdots\supset\cV_i\supset\cV_{i+1}\supset\cdots.
    \end{align*}
    Since $\cV_0=\ker H$ is finite-dimensional, there exists a nonnegative integer $k\leq\dim\ker H\leq n-1$ such that $\cV_k=\cV_{k+1}$.
    It follows immediately from \eqref{eq:cV} that 
    \begin{align*}
        \cV\triangleq\cV_k=\cV_j,\quad\forall j\geq k.
    \end{align*}
    Hence, $\cV$ satisfies \eqref{eq:ABCD-cV}.
    We next show that $\cV$ is the largest subspace of $\ker H$ satisfying \eqref{eq:ABCD-cV}.
    Let $\cW$ be any subspace of $\ker H$ satisfying \eqref{eq:ABCD-cV} with $\cV$ replaced by $\cW$.
    We show by induction that $\cW\subset\cV_i$ for any $i\geq0$.
    Clearly, $\cW\subset\ker H=\cV_0$.
    Suppose that $\cW\subset\cV_i$ for some $i\geq0$.
    For any $x\in\cW$, there exists an $a\in\dbR^m$ such that
    \begin{align*}
        Ax+Ba,\quad Cx+Da\in\cW\subset\cV_i.
    \end{align*}
    It follows from \eqref{eq:cV} that $x\in\cV_{i+1}$.
    Hence, $\cW\subset\cV_{i+1}$.
    By induction, $\cW\subset\cV_i$ for all $i\geq0$, which implies that $\cW\subset\cV_k=\cV$.
    This proves (iii).
    
    Finally, by \autoref{thm:point-open-closed-loop-equivalent}, there exists a matrix $\Theta\in\dbR^{m\times n}$ such that $\sE=\cD[A+B\Theta,C+D\Theta]$.
    Thus, by \autoref{thm:reduced-stable},
    \begin{align*}
        (A+B\Theta)\sE\subset\sE,\quad(C+D\Theta)\sE\subset\sE.
    \end{align*}
    For any $x\in\sE$, taking $a=\Theta x$, we have
    \begin{align*}
        Ax+Ba=(A+B\Theta)x\in\sE,\quad Cx+Da=(C+D\Theta)x\in\sE.
    \end{align*}
    Therefore, $\sE$ satisfies \eqref{eq:ABCD-cV}.
    Since $\sE\subset\ker H$ by \autoref{prop:trajectory}, it follows from (iii) that $\sE\subset\cV\subset\ker H$.
    This completes the proof.
\end{proof}

By \autoref{lem:cV} (ii), if $\cV_{n-1}=\{0\}$, then $\sE=\{0\}$.
When $\cV_{n-1}\neq\{0\}$, the following theorem shows that the computation of $\sE$ can be reduced to that of the maximal stabilizable subspace of a lower-dimensional system.

\begin{theorem}
\label{thm:sE-sE1}
    Suppose that $H\in\sH$ and $\cV_{n-1}\neq\{0\}$.
    Let $r=\dim\cV_{n-1}$ and let $N\in\dbR^{n\times r}$ have orthonormal columns spanning $\cV_{n-1}$.
    Define
    \begin{align*}
        A_1=N^{\top}(AN+B\G),\quad B_1=N^{\top}B\Lambda,\quad C_1=N^{\top}(CN+D\Gamma),\quad D_1=N^{\top}D\Lambda,
    \end{align*}
where
\begin{align*}
    Q=I-NN^{\top},\quad F=
    \begin{pmatrix}
        QAN\\QCN
    \end{pmatrix},\quad
    G=
    \begin{pmatrix}
        QB\\QD
    \end{pmatrix},\quad\Gamma=-G^{\dagger}F,\quad\Lambda=I-G^{\dagger}G.
\end{align*}
    Let $\sE_1$ denote the maximal stabilizable subspace of system $[A_1,C_1;B_1,D_1]$.
    Then $\sE=N\sE_1$.
\end{theorem}

\begin{proof}
    By \autoref{lem:cV} (ii), $\cV_{n-1}=\cV_n$.
    Thus, for any $y\in\dbR^r$, we have $Ny\in\cV_n$.
    By \eqref{eq:cV}, there exists an $a\in\dbR^m$ such that 
    \begin{align*}
        ANy+Ba,\quad CNy+Da\in\cV_{n-1},
    \end{align*}
    which implies that $Fy+Ga=0$.
    Hence, $\im F\subset\im G$.
    It follows that 
    \begin{align*}
        F+G\Gamma=(I-GG^{\dagger})F=0,\quad G\Lambda=0.
    \end{align*}
    By the definitions of $F$ and $G$, we have
    \begin{align*}
        Q(AN+B\G)=0,\quad QB\Lambda=0,\quad Q(CN+D\G)=0,\quad QD\Lambda=0.
    \end{align*}
    Since $Q=I-NN^{\top}$, we obtain
    \begin{align}
    \label{eq:A-A1-B-B1-C-C1-D-D1}
        AN+B\G=NA_1,\quad B\Lambda=NB_1,\quad CN+D\Gamma=NC_1,\quad D\Lambda=ND_1.
    \end{align}
    
    We first show that $\sE\subset N\sE_1$.
    Let $x\in\sE$ and $u(\cdot)$ be an admissible control from $x$.
    Denote $X(\cdot;x,u)$ by $X(\cdot)$.
    By \autoref{lem:invariant} and \autoref{lem:cV} (ii),
    \begin{align*}
        X(s)\in\sE\subset\cV_n\quad\as,\quad\forall s\geq0.
    \end{align*}
    Set $X_1(\cdot)=N^{\top}X(\cdot)$.
    Then $X(\cdot)=NX_1(\cdot)$.
    On the other hand,
    \begin{align*}
        0=d[QX(s)]=Q[ANX_1(s)+Bu(s)]ds+Q[CNX_1(s)+Du(s)]dW(s).
    \end{align*}
    By the uniqueness of the semimartingale decomposition,
    \begin{align*}
        Q[ANX_1(s)+Bu(s)]=0,\quad Q[CNX_1(s)+Du(s)]=0,\quad ds\otimes d\dbP\text{-}\ae,
    \end{align*}
    which implies that 
    \begin{align*}
        FX_1(s)+Gu(s)=0\quad ds\otimes d\dbP\text{-}\ae
    \end{align*}
    Consequently,
    \begin{align*}
        u(s)=-G^{\dagger}FX_1(s)+(I-G^{\dagger}G)u(s)=\G X_1(s)+\Lambda u(s).
    \end{align*}
    It follows that 
    \begin{align*}
        dX_1(s)=[A_1X_1(s)+B_1u(s)]ds+[C_1X_1(s)+D_1u(s)]dW(s).
    \end{align*}
    Since $X_1(0)=N^{\top}x$ and $X_1(\cdot)$ is square-integrable, $u(\cdot)$ is an admissible control from $N^{\top}x$ for system $[A_1,C_1;B_1,D_1]$.
    Thus, $N^{\top}x\in\sE_1$.
    Hence, $x=NN^{\top}x\in N\sE_1$.
    This proves that $\sE\subset N\sE_1$.

    Conversely, let $x_1\in\sE_1$ and $v(\cdot)$ be an admissible control from $x_1$ for system $[A_1,C_1;B_1,D_1]$.
    Let $X_1(\cdot)$ be the corresponding state process.
    Define 
    \begin{align*}
        X(\cdot)=NX_1(\cdot),\quad u(\cdot)=\G X_1(\cdot)+\Lambda v(\cdot).
    \end{align*}
    Then $X(\cdot)$ and $u(\cdot)$ are square-integrable.
    By \eqref{eq:A-A1-B-B1-C-C1-D-D1},
    \begin{align*}
        dX(s)=[AX(s)+Bu(s)]ds+[CX(s)+Du(s)]dW(s).
    \end{align*}
    Since $X(0)=Nx_1    $, we have $Nx_1\in\sE$.
    Thus, $N\sE_1\subset\sE$.
    This completes the proof.
\end{proof}

Combining \autoref{thm:stabilizable-Hautus} and \autoref{thm:sE-sE1}, we obtain the following procedure for computing the maximal stabilizable subspace $\sE$ by successive dimension reduction.

\begin{theorem}
\label{thm:maximal-stabilizable-subspace-iteration}
    The maximal stabilizable subspace $\sE$ of system $[A,C;B,D]$ can be computed by the following procedure.
    Set 
    \begin{align*}
        n_0\triangleq n,\quad(A_0,B_0,C_0,D_0)\triangleq(A,B,C,D),\quad N_0=I_n.
    \end{align*}
    At each stage $j\geq0$, define 
    \begin{align*}
        \sH_j\triangleq\{H\in\bar\dbS_+^{n_j}\setminus\{0\}:\cM_j(H)\geq0\},
    \end{align*}
    where
    \begin{align*}
        \cM_j(H)\triangleq
        \begin{pmatrix}
            A_j^{\top}H+HA_j+C_j^{\top}HC_j&HB_j+C_j^{\top}HD_j\\
            B_j^{\top}H+D_j^{\top}HC_j&D_j^{\top}HD_j
        \end{pmatrix}.
    \end{align*}
    \begin{enumerate}[(i)]
        \item If $\sH_j=\emptyset$, terminate the procedure and obtain
        \begin{align*}
            \sE=\im(N_0N_1\cdots N_j),\quad\dim\sE=n_j.
        \end{align*}
        \item If $\sH_j\neq\emptyset$, choose any $H_j\in\sH_j$.
        Starting with $\cV_0^{(j)}=\ker H_j$, construct the sequence $\{\cV_i^{(j)}\}_{i=0}^{n_j-1}$ as in \eqref{eq:cV} with $(A,B,C,D)$ replaced by $(A_j,B_j,C_j,D_j)$.
        Set $n_{j+1}=\dim\cV_{n_j-1}^{(j)}$.
        If $n_{j+1}=0$, terminate the procedure and obtain $\sE=\{0\}$.
        Otherwise, let $N_{j+1}\in\dbR^{n_j\times n_{j+1}}$ have orthonormal columns spanning $\cV_{n_j-1}^{(j)}$.
        Set 
        \begin{align*}
            \begin{cases}
                Q_j=I-N_{j+1}N_{j+1}^{\top},\quad F_j=
            \begin{pmatrix}
                Q_jA_jN_{j+1}\\Q_jC_jN_{j+1}
            \end{pmatrix},\quad
            G_j=
            \begin{pmatrix}
                Q_jB_j\\Q_jD_j
            \end{pmatrix},\\
            \G_j=-G_j^{\dagger}F_j,\quad \Lambda_j=I-G_j^{\dagger}G_j,
            \end{cases}
        \end{align*}
        and define
        \begin{align*}
            \begin{cases}
                A_{j+1}=N_{j+1}^{\top}(A_jN_{j+1}+B_j\G_j),\quad B_{j+1}=N_{j+1}^{\top}B_j\Lambda_j,\\ C_{j+1}=N_{j+1}^{\top}(C_jN_{j+1}+D_j\G_j),\quad D_{j+1}=N_{j+1}^{\top}D_j\Lambda_j.
            \end{cases}
        \end{align*}
        Then proceed to stage $j+1$.
    \end{enumerate}
    The procedure terminates after at most $n$ stages.
\end{theorem}

\begin{proof}
    Let $\sE_j$ denote the maximal stabilizable subspace of system $[A_j,C_j;B_j,D_j]$, so that $\sE_0=\sE$.
    Whenever $\sH_j\neq\emptyset$ and $n_{j+1}>0$, \autoref{thm:sE-sE1} gives $\sE_j=N_{j+1}\sE_{j+1}$.
    Consequently, at every stage $j$ reached by the procedure, 
    \begin{align*}
        \sE=N_0N_1\cdots N_j\sE_j.
    \end{align*}
    If $\sH_j=\emptyset$, \autoref{thm:stabilizable-Hautus} implies that $\sE_j=\dbR^{n_j}$.
    Hence,
    \begin{align*}
        \sE=\im(N_0N_1\cdots N_j).
    \end{align*}
    Since $N_0N_1\cdots N_j$ has orthonormal columns, we have $\dim\sE=n_j$.
    If $n_{j+1}=0$, \autoref{lem:cV} (ii) gives $\sE_j\subset\cV_{n_j-1}^{(j)}=\{0\}$.
    Thus, $\sE_j=\{0\}$ and consequently $\sE=\{0\}$.
    Finally, since $H_j\neq0$, \autoref{lem:cV} implies that every non-terminal stage satisfies 
    \begin{align*}
        1\leq n_{j+1}=\dim\cV_{n_j-1}^{(j)}\leq\dim\ker H_j=n_j-\rank H_j<n_j.
    \end{align*}
    Thus, the state dimension strictly decreases at each non-terminal stage.
    Since $n_0=n$, the procedure terminates after at most $n$ stages.
    This completes the proof.
\end{proof}

\subsection{Semidefinite programming}

We now present a method for computing the maximal stabilizable subspace $\sE$ by semidefinite programming.
Let $\cM^*:\dbS^{n+m}\to\dbS^n$ denote the adjoint operator of $\cM$.
A direct calculation gives
\begin{align*}
    \cM^*(Z)=AS+SA^{\top}+BY+Y^{\top}B^{\top}+
    \begin{pmatrix}
        C&D
    \end{pmatrix}
    Z
    \begin{pmatrix}
        C^{\top}\\D^{\top}
    \end{pmatrix},\quad
    \forall Z=
    \begin{pmatrix}
        S&Y^{\top}\\Y&R
    \end{pmatrix}\in\dbS^{n+m},
\end{align*}
where $S\in\dbS^n$, $Y\in\dbR^{m\times n}$, and $R\in\dbS^m$.
The following lemma characterizes the positive semidefinite matrices $Q$ whose ranges are contained in $\sE$.

\begin{lemma}
\label{lem:cM*-sE}
    Suppose that $Q\in\bar\dbS_+^n$.
    Then $\im Q\subset\sE$ if and only if there exists $Z\in\bar\dbS_+^{n+m}$ such that $\cM^*(Z)+Q=0$.
\end{lemma}

\begin{proof}
    Let $x_1,\cdots,x_n$ be the columns of $Q^{\frac{1}{2}}$.
    Then
    \begin{align*}
        Q=\sum_{i=1}^nx_ix_i^{\top},\quad\im Q=\im Q^{\frac{1}{2}}=\Span\{x_1,\cdots,x_n\}.
    \end{align*}
    Suppose that $\im Q\subset\sE$.
    Then $x_i\in\sE$ for all $1\leq i\leq n$.
    For each $1\leq i\leq n$, let $u_i(\cdot)$ be an admissible control from $x_i$ and $X_i(\cdot)$ be the corresponding state process.
    Define 
    \begin{align*}
        Z_i(t)\triangleq\dbE\int_0^t
        \begin{pmatrix}
            X_i(s)\\u_i(s)
        \end{pmatrix}
        \begin{pmatrix}
            X_i(s)^{\top}&u_i(s)^{\top}
        \end{pmatrix}ds.
    \end{align*}
    Since both $X_i(\cdot)$ and $u_i(\cdot)$ are square-integrable, the following limit exists: 
    \begin{align*}
        Z_i\triangleq\lim_{s\to\infty}Z_i(s)\in\bar\dbS_+^{n+m}.
    \end{align*}
    Applying It\^o's formula to $X_i(\cdot)X_i(\cdot)^{\top}$ and taking expectations, we obtain
    \begin{align*}
        \dbE[X_i(t)X_i(t)^{\top}]-x_ix_i^{\top}=\cM^*(Z_i(t)).
    \end{align*}
    Since $X_i(\cdot)$ is square-integrable, there exists a sequence $t_k\to\infty$ such that $\lim_{k\to\infty}\dbE|X_i(t_k)|^2=0$.
    Letting $t=t_k\to\infty$ in the above equality, we obtain 
    \begin{align*}
        \cM^*(Z_i)+x_ix_i^{\top}=0.
    \end{align*}
    Setting $Z=\sum_{i=1}^nZ_i\geq0$, we have
    \begin{align*}
        \cM^*(Z)+Q=\sum_{i=1}^n[\cM^*(Z_i)+x_ix_i^{\top}]=0.
    \end{align*}

    Conversely, suppose that there exists a $Z\in\bar\dbS_+^{n+m}$ such that $\cM^*(Z)+Q=0$.
    Let $P(\cdot)$ be the solution of \eqref{eq:Riccati}.
    Then
    \begin{align*}
        \sum_{i=1}^nx_i^{\top}P(s)x_i=\tr[P(s)Q]=-\tr[P(s)\cM^*(Z)]=-\tr[\cM(P(s))Z]\leq\tr(Z),\quad\forall s\geq0，
    \end{align*}
    where the last inequality follows from \eqref{eq:cM-Riccati} and $Z\geq0$.
    Since $P(s)\geq0$, it follows that
    \begin{align*}
        \sup_{s\geq0}x_i^{\top}P(s)x_i\leq\tr(Z)<\infty,\quad\forall 1\leq i\leq n.
    \end{align*}
    By \autoref{thm:maximal-stabilizable-set} (ii), $x_i\in\sE$ for all $1\leq i\leq n$.
    Hence,
    \begin{align*}
        \im Q=\Span\{x_1,\cdots,x_n\}\subset\sE.
    \end{align*}
    This completes the proof.
\end{proof}

\begin{theorem}
\label{thm:SP}
Consider the following semidefinite programming problem:
\begin{align}
\label{eq:SP}
    \begin{cases}
        \max\limits_{Q\in\bar\dbS_+^n,Z\in\bar\dbS_+^{n+m}}\tr(Q)\\
        \text{subject to }\quad Q\leq I,\quad\cM^*(Z)+Q=0.
    \end{cases}
\end{align}
Then problem \eqref{eq:SP} admits an optimal solution.
Let $(\bar Q,\bar Z)$ be any optimal solution of \eqref{eq:SP} and write
\begin{align*}
    \bar Z=
    \begin{pmatrix}
        \bar S&\bar Y^{\top}\\\bar Y&\bar R
    \end{pmatrix},\quad
    \bar S\in\bar\dbS_+^n,\quad\bar Y\in\dbR^{m\times n},\quad\bar R\in\bar\dbS_+^m.
\end{align*}
Then the following assertions hold.
\begin{enumerate}[(i)]
    \item The matrix $\bar Q$ is the orthogonal projection onto $\sE$.
    Consequently,
    \begin{align*}
    \im\bar Q=\sE,\quad\tr(\bar Q)=\dim\sE,\quad\bar Q=\Pi\Pi^{\dagger},
    \end{align*}
    where $\Pi$ is defined by \eqref{eq:Pi}.
    \item The matrix $\Theta\triangleq\bar Y\bar S^{\dagger}$ is a common stabilizer of system $[A,C;B,D]$ from every $x\in\sE$.
\end{enumerate}
\end{theorem}

\begin{proof}
    By \autoref{thm:maximal-stabilizable-set}, $\sE=\im\Pi$.
    Set $\wt Q=\Pi\Pi^{\dagger}$.
    Then $\wt Q$ is the orthogonal projection onto $\sE$.
    In particular,
    \begin{align*}
        0\leq\wt Q\leq I,\quad\im\wt Q=\sE,\quad\tr(\wt Q)=\dim\sE.
    \end{align*}
    By \autoref{lem:cM*-sE}, there exists a $\wt Z\in\bar\dbS_+^{n+m}$ such that $\cM^*(\wt Z)+\wt Q=0$.
    Hence, $(\wt Q,\wt Z)$ is a feasible solution of \eqref{eq:SP}.
    On the other hand, let $(Q,Z)$ be any feasible solution of \eqref{eq:SP}.
    By \autoref{lem:cM*-sE}, we have $\im Q\subset\sE=\im\wt Q$.
    Since $\wt Q$ is the orthogonal projection onto $\sE$ and $Q$ is symmetric,
    \begin{align*}
        \wt QQ=Q\wt Q=Q.
    \end{align*}
    It follows from $Q\leq I$ that 
    \begin{align*}
        Q=\wt QQ\wt Q\leq\wt Q^2=\wt Q.
    \end{align*}
    Consequently, $\tr(Q)\leq\tr(\wt Q)$, which shows that  $(\wt Q,\wt Z)$ is an optimal solution of \eqref{eq:SP}.
    Now let $(\bar Q,\bar Z)$ be any optimal solution of \eqref{eq:SP}.
    By the above arguments, 
    \begin{align*}
        \wt Q-\bar Q\geq0,\quad\tr(\wt Q-\bar Q)=0,
    \end{align*}
    which implies that $\bar Q=\wt Q$.
    This proves (i).

    Since $\bar Z\geq0$, by the generalized Schur complement, we have
    \begin{align*}
        \bar Y=\bar Y\bar S^{\dagger}\bar S=\Theta\bar S,\quad\bar R\geq\bar Y\bar S^{\dagger}\bar Y^{\top}=\Theta\bar S\Theta^{\top}.
    \end{align*}
    It follows from $\cM^*(\bar Z)+\bar Q=0$ that
    \begin{align*}
        Q_{\Theta}\triangleq-A_{\Theta}\bar S-\bar SA_{\Theta}^{\top}-C_{\Theta}\bar SC_{\Theta}^{\top}=\bar Q+D(\bar R-\Theta\bar S\Theta^{\top})D^{\top}\geq\bar Q\geq0,
    \end{align*}
    where $A_{\Theta}=A+B\Theta$ and $C_{\Theta}=C+D\Theta$.
    Now consider system $[A_{\Theta},C_{\Theta};0,0]$, whose maximal stabilizable subspace is precisely $\cD(\Theta)$.
    Note that
    \begin{align*}
        A_{\Theta}\bar S+\bar SA_{\Theta}^{\top}+
        \begin{pmatrix}
            C_{\Theta}&0
        \end{pmatrix}
        \bar Z
        \begin{pmatrix}
            C_{\Theta}^{\top}\\0
        \end{pmatrix}
        +Q_{\Theta}=A_{\Theta}\bar S+\bar SA_{\Theta}^{\top}+C_{\Theta}\bar SC_{\Theta}^{\top}+Q_{\Theta}=0.
    \end{align*}
    Since $\bar Z\geq0$ and $Q_{\Theta}\geq0$, applying \autoref{lem:cM*-sE} to system $[A_{\Theta},C_{\Theta};0,0]$ yields $\im Q_{\Theta}\subset\cD(\Theta)$.
    Therefore, we obtain $\sE=\im\bar Q\subset\im Q_{\Theta}\subset\cD(\Theta)$.
    This completes the proof.
\end{proof}

\subsection{The Backward-structured SDEs}
\label{sec:backward-case}

We now consider the case where the control coefficient $D$ in the diffusion term of \eqref{eq:system} has full row rank.
We first show that a transformation of system \eqref{eq:system} into a backward-structured SDE (see \cite{peng1994}) preserves its maximal stabilizable subspace.

\begin{proposition}
\label{prop:preserve-maximal-stabilizable-subspace}
    Suppose that $\rank D=n$.
    Define 
    \begin{align*}
        \hA=A-BD^{\dagger}C,\quad\hB=B(I-D^{\dagger}D),\quad\hC=BD^{\dagger}.
    \end{align*}
    Then systems $[A,C;B,D]$ and $[\hA,0;(\hB,\hC),(0,I_n)]$ have the same maximal stabilizable subspace.
\end{proposition}

\begin{proof}
    Let $u(\cdot)$ be an admissible control from $x$ for system $[A,C;B,D]$ and let $X(\cdot)$ be the corresponding state process.
    Set
    \begin{align*}
        v(\cdot)=u(\cdot),\quad z(\cdot)=CX(\cdot)+Du(\cdot).
    \end{align*}
    Then $v(\cdot)$ and $z(\cdot)$ are square-integrable and 
    \begin{align*}
        \hA X+\hB v+\hC z=AX+Bu.
    \end{align*}
    Hence, $(v,z)$ is an admissible control pair from $x$ for system $[\hA,0;(\hB,\hC),(0,I_n)]$.

    Conversely, let $(v,z)$ be an admissible control pair from $x$ for system $[\hA,0;(\hB,\hC),(0,I_n)]$ and let $X(\cdot)$ be the corresponding state process.
    Set
    \begin{align*}
        u(\cdot)=D^{\dagger}[z(\cdot)-CX(\cdot)]+(I-D^{\dagger}D)v(\cdot).
    \end{align*}
    Thus $u(\cdot)$ is square-integrable.
    Since $DD^{\dagger}=I$, we have
    \begin{align*}
        AX+Bu=\hA X+\hB v+\hC z,\quad CX+Du=z.
    \end{align*}
    Thus, $u(\cdot)$ is an admissible control from $x$ for system $[A,C;B,D]$.
    This completes the proof.
\end{proof}

In view of \autoref{prop:preserve-maximal-stabilizable-subspace}, it suffices to determine the maximal stabilizable subspace of the following backward-structured SDE:
 \begin{align}
    \label{eq:SDE-backward-t=0}
    \begin{cases}
        dX(s)=[AX(s)+Bu(s)+Cz(s)]ds+z(s)dW(s),\\
        X(0)=x\in\dbR^n.
    \end{cases}
\end{align}
Here $A,C\in\dbR^{n\times n}$ and $B\in\dbR^{n\times m}$ are constant matrices, and both $u$ and $z$ are controls.
Throughout this subsection, we denote by $X(\cdot;x,u,z)$ the solution of \eqref{eq:SDE-backward-t=0} with initial state $x$ and control pair $(u,z)$ and by $\sE$ the maximal stabilizable subspace of \eqref{eq:SDE-backward-t=0}.

\ms

We next recall the following Hautus-type criterion for the $L^2$-stabilizability of system \eqref{eq:SDE-backward-t=0}, established by Sun \cite[Theorem 4.6]{sun2026}.
Set
\begin{align*}
    \sH=\{H\in\bar\dbS_+^n\setminus\{0\}:\exists\lambda\leq0\text{ such that }\cL_{(-A,C)}(H)=\lambda H\text{ and }B^{\top}H=0\},
\end{align*}
where
\begin{align*}
    \cL_{(-A,C)}(H)=-HA-A^{\top}H+C^{\top}HC,\quad H\in\dbS^n.
\end{align*}

\begin{lemma}[\cite{sun2026}]
\label{lem:Hautus-stabilizability}
    System \eqref{eq:SDE-backward-t=0} is $L^2$-stabilizable if and only if $\sH=\emptyset$.
\end{lemma}

By \autoref{lem:Hautus-stabilizability}, $\sH=\emptyset$ if and only if $\sE=\dbR^n$.
When $\sH\neq\emptyset$, we shall show that, for any $H\in\sH$, system \eqref{eq:SDE-backward-t=0} can be reduced directly to $\ker H$, without first constructing a sequence of subspaces as in \eqref{eq:cV}.
To this end, we first establish the following result.

\begin{proposition}
\label{prop:invariant-backward}
    Suppose that $\sH\neq\emptyset$.
    Let $H\in\sH$, $x\in\sE$, and $(u,z)\in L_{\dbF}^2(0,\infty;\dbR^m)\times L_{\dbF}^2(0,\infty;\dbR^n)$ such that $X(\cdot;x,u,z)\in L_{\dbF}^2(0,\infty;\dbR^n)$.
    Then 
    \begin{align*}
        X(s;x,u,z)\in\ker H\quad\as,\quad\forall s\geq0;\quad z(s)\in\ker H,\quad ds\otimes d\dbP\text{-}\ae
    \end{align*}
    Consequently, $\sE\subset\ker H$.
\end{proposition}

\begin{proof}
    Write $\cL=\cL_{(-A,C)}$ and $X(\cdot)=X(\cdot;x,u,z)$.
    Since $H\in\sH$, there exists $\lambda\leq0$ such that $\cL(H)=\lambda H$.
    Fix $t\geq0$ and let $\Phi_t(\cdot)$ solve the following matrix-valued SDE:
    \begin{align*}
        \begin{cases}
            d\Phi_t(s)=-\Phi_t(s)Ads-\Phi_t(s)CdW(s),\quad s\geq t,\\
            \Phi_t(t)=I_n.
        \end{cases}
    \end{align*}
    Applying It\^o's formula to $\Phi_t(\cdot)^{\top}H\Phi_t(\cdot)$ and using $\cL(H)=\lambda H$, we obtain 
    \begin{align*}
        \dbE|H^{\frac{1}{2}}\Phi_t(s)|^2=\tr\dbE[\Phi_t(s)^{\top}H\Phi_t(s)]=\tr e^{(s-t)\cL}(H)=e^{\lambda(s-t)}\tr H,\quad s\geq t.
    \end{align*}
    Since $B^{\top}H=0$, we obtain
    \begin{align*}
        \dbE|H^{\frac{1}{2}}\Phi_t(s)B|^2=e^{\lambda(s-t)}\tr(B^{\top}HB)=0,\quad\forall s\geq t,
    \end{align*}
     which gives
    \begin{align*}
        H^{\frac{1}{2}}\Phi_t(s)B=0\quad\as,\quad\forall s\geq t.
    \end{align*}
    Applying It\^o's formula to $H^{\frac{1}{2}}\Phi_tX$, we obtain 
    \begin{align*}
        d(H^{\frac{1}{2}}\Phi_t X)=H^{\frac{1}{2}}\Phi_t Buds+H^{\frac{1}{2}}\Phi_t(z-CX)dW=H^{\frac{1}{2}}\Phi_t(z-CX)dW.
    \end{align*}
    The standard finite-horizon $L^2$-estimates of $\Phi_t(\cdot)$ and $X(\cdot)$ show that $\{H^{\frac{1}{2}}\Phi_t(s)X(s)\}_{s\geq t}$ is a martingale.
    Consequently, for any $T>t$,
    \begin{align*}
        \dbE|H^{\frac{1}{2}}X(t)|&=\dbE|\dbE[H^{\frac{1}{2}}\Phi_t(T)X(T)|\cF_t]|\leq\dbE\dbE[|H^{\frac{1}{2}}\Phi_t(T)X(T)||\cF_t]\\
        &=\dbE|H^{\frac{1}{2}}\Phi_t(T)X(T)|\leq[\dbE|H^{\frac{1}{2}}\Phi_t(T)|^2]^\frac{1}{2}[\dbE|X(T)|^2]^{\frac{1}{2}}\\
        &=e^{\frac{\lambda}{2}(T-t)}(\tr H)^{\frac{1}{2}}[\dbE|X(T)|^2]^{\frac{1}{2}}.
    \end{align*}
    Since $\int_0^{\infty}\dbE|X(s)|^2ds<\infty$, there exists a sequence $T_k\to\infty$ such that $\dbE|X(T_k)|^2\to0$.
    Since $\lambda\leq0$, letting $k\to\infty$ in the preceding inequality gives $\dbE|H^{\frac{1}{2}}X(t)|=0$.
    Thus $H^{\frac{1}{2}}X(t)=0$ almost surely.
    Since $t\geq0$ is arbitrary, 
    \begin{align*}
        X(t)\in\ker H\quad\as,\quad\forall t\geq0.
    \end{align*}
    In particular, $x=X(0)\in\ker H$.
    Since $x\in\sE$ was arbitrary, it follows that $\sE\subset\ker H$.
    Finally, multiplying \eqref{eq:SDE-backward-t=0} by $H^{\frac{1}{2}}$ and using $H^{\frac{1}{2}}X(\cdot)=0$, we obtain
    \begin{align*}
        0=d(H^{\frac{1}{2}}X)=H^{\frac{1}{2}}(AX+Bu+Cz)ds+H^{\frac{1}{2}}zdW.
    \end{align*}
    By the uniqueness of the semimartingale decomposition, 
    \begin{align*}
        H^{\frac{1}{2}}z(s)=0,\quad ds\otimes\dbP\text{-}\ae
    \end{align*}
    This completes the proof.
\end{proof} 

Fix any $H\in\sH$. 
If $\ker H=\{0\}$, then $\sE=\{0\}$ by \autoref{prop:invariant-backward}.
Otherwise, the following theorem shows that system \eqref{eq:SDE-backward-t=0} can be reduced directly to $\ker H$.

\begin{theorem}
\label{thm:reduced-maximal-stabilizable-subspace}
    Let $H\in\sH$, and $r_1\triangleq\dim\ker H>0$.
    Let $N_1\in\dbR^{n\times r_1}$ have orthonormal columns spanning $\ker H$.
    Define
    \begin{align*}
        A_1=N_1^{\top}AN_1,\quad B_1=N_1^{\top}B,\quad C_1=N_1^{\top}CN_1
    \end{align*}
    and consider the system
    \begin{align}
    \label{eq:reduced-backward-system}
        \begin{cases}
            dX_1(s)=[A_1X_1(s)+B_1u_1(s)+C_1z_1(s)]ds+z_1(s)dW(s),\\
            X_1(0)=x_1.
        \end{cases}
    \end{align}
    Let $\sE_1$ denote the maximal stabilizable subspace of system \eqref{eq:reduced-backward-system}.
    Then $\sE=N_1\sE_1$.
\end{theorem}

\begin{proof}
    Since $H\in\sH$, we obtain $HB=0$ and there exists $\lambda\leq0$ such that 
    \begin{align}
    \label{eq:matrix-identity}
        -HA-A^{\top}H+C^{\top}HC=\lambda H.
    \end{align}
    For any $y\in\ker H$, 
    \begin{align*}
        y^{\top}C^{\top}HCy=y^{\top}(HA+A^{\top}H+\lambda H)y=0.
    \end{align*}
    Since $H$ is positive semidefinite, it follows that $HCy=0$.
    Multiplying \eqref{eq:matrix-identity} by $y$ then gives $HAy=0$.
    Hence 
    \begin{align*}
        A\ker H\subset\ker H,\quad C\ker H\subset\ker H,\quad\im B\subset\ker H.
    \end{align*}
    Since $N_1N_1^{\top}$ is the orthogonal projection onto $\ker H$, we obtain
    \begin{align}
    \label{eq:coefficients-reduced-coefficients}
        N_1A_1=N_1N_1^{\top}AN_1=AN_1,\quad N_1C_1=N_1N_1^{\top}CN_1=CN_1,\quad N_1B_1=N_1N_1^{\top}B=B.
    \end{align}
    In view of \eqref{eq:coefficients-reduced-coefficients} and \autoref{prop:invariant-backward}, the rest of the proof is similar to that of \autoref{thm:reduced-system}.
\end{proof}

Since the reduced system \eqref{eq:reduced-backward-system} has the same structure as \eqref{eq:SDE-backward-t=0}, we can apply the Hautus-type criterion in \autoref{lem:Hautus-stabilizability} and the dimension reduction in \autoref{thm:reduced-maximal-stabilizable-subspace} recursively to obtain the following procedure.

\begin{theorem}
\label{thm:backward-iteration}
    The maximal stabilizable subspace $\sE$ of system \eqref{eq:SDE-backward-t=0} can be computed by the following procedure.
    Set 
    \begin{align*}
        r_0\triangleq n,\quad(A_0,B_0,C_0)\triangleq(A,B,C),\quad N_0=I_n.
    \end{align*}
    At each stage $j\geq0$, define
    \begin{align*}
        \sH_j=\{H\in\bar\dbS_+^{r_j}\setminus\{0\}:\exists\lambda\leq0\text{ such that }\cL_{(-A_j,C_j)}(H)=\lambda H\text{ and }B_j^{\top}H=0\}.
    \end{align*}
    \begin{enumerate}[(i)]
        \item If $\sH_j=\emptyset$, terminate the procedure and obtain 
        \begin{align*}
            \sE=\im(N_0N_1\cdots N_j).
        \end{align*}
        \item If $\sH_j\neq\emptyset$, choose any $H_j\in\sH_j$ and set $r_{j+1}=\dim\ker H_j$.
        If $r_{j+1}=0$, terminate the procedure and obtain $\sE=\{0\}$.
        Otherwise, let $N_{j+1}\in\dbR^{r_j\times r_{j+1}}$ be a matrix whose columns form an orthonormal basis of $\ker H_j$, and define
        \begin{align*}
            A_{j+1}=N_{j+1}^{\top}A_jN_{j+1},\quad B_{j+1}=N_{j+1}^{\top}B_j,\quad C_{j+1}=N_{j+1}^{\top}C_jN_{j+1}.
        \end{align*}
        Then proceed to stage $j+1$.
    \end{enumerate}
    The procedure terminates after at most $n$ stages.
\end{theorem}

\begin{proof}
   The result follows from \autoref{lem:Hautus-stabilizability}, \autoref{prop:invariant-backward} and \autoref{thm:reduced-maximal-stabilizable-subspace} by the same argument as in the proof of \autoref{thm:maximal-stabilizable-subspace-iteration}.
\end{proof}

We conclude this subsection by characterizing the maximal stabilizable subspace $\sE$ of system \eqref{eq:SDE-backward-t=0} in terms of an algebraic Riccati equation.
To this end, we first establish the following result.

\begin{lemma}
\label{lem:backward-Riccati-maximal-stabilizable-subspace}
    Suppose that $S\in\bar\dbS_+^n$ satisfies 
    \begin{align}
    \label{eq:backward-Riccati-inequality}
        -AS-SA^{\top}+CSC^{\top}+BB^{\top}-S^2\geq0.
    \end{align}
    Then $\im S\subset\sE$.
\end{lemma}
    
\begin{proof}
    We proceed by induction on the state dimension $n$.
    If $\sH=\emptyset$, then $\sE=\dbR^n$ by \autoref{lem:Hautus-stabilizability}, and the assertion holds trivially.
    Otherwise, let $H\in\sH$ with corresponding $\lambda\leq0$.
    Since $H,S\geq0$ and $B^{\top}H=0$, it follows from \eqref{eq:backward-Riccati-inequality} that 
    \begin{align*}
        0&\leq\tr[H(-AS-SA^{\top}+CSC^{\top}+BB^{\top}-S^2)]\\
        &=\tr[(-HA-A^{\top}H+C^{\top}HC)S]-\tr(HS^2)\\
        &=\lambda\tr(HS)-\tr(HS^2)\leq-\tr(SHS)\leq0.
    \end{align*}
    Hence $HS=0$, and thus $\im S\subset\ker H$.
    If $\ker H=\{0\}$, then $S=0$ and the assertion follows.
    In particular, this proves the assertion for $n=1$.

    Now suppose that $n\geq2$ and that the assertion holds for all systems of dimension less than $n$.
    Set $r_1\triangleq\dim\ker H$.
    It remains to consider the case where $0<r_1<n$.
    Let $N_1,A_1,B_1,C_1$ be defined as in \autoref{thm:reduced-maximal-stabilizable-subspace}.
    Since $N_1N_1^{\top}$ is the orthogonal projection onto $\ker H$ and $\im S\subset\ker H$, we have $N_1N_1^{\top}S=S$.
    By symmetry of $S$,
    \begin{align*}
        S=N_1N_1^{\top}SN_1N_1^{\top}=N_1S_1N_1^{\top},
    \end{align*}
    where $S_1\triangleq N_1^{\top}SN_1\geq0$.
    It follows from \eqref{eq:backward-Riccati-inequality} that 
    \begin{align*}
        0&\leq N_1^{\top}(-AS-SA^{\top}+CSC^{\top}+BB^{\top}-S^2)N_1\\
        &=-A_1S_1-S_1A_1^{\top}+C_1S_1C_1^{\top}+B_1B_1^{\top}-S_1^2.
    \end{align*}
    Since $r_1<n$, the induction hypothesis yields $\im S_1\subset\sE_1$, where $\sE_1$ is the maximal stabilizable subspace of system \eqref{eq:reduced-backward-system}.
    Therefore, by \autoref{thm:reduced-maximal-stabilizable-subspace},
    \begin{align*}
        \im S=N_1\im S_1\subset N_1\sE_1=\sE.
    \end{align*}
    This completes the proof.
\end{proof}

We now show that the inclusion in \autoref{lem:backward-Riccati-maximal-stabilizable-subspace} becomes an equality for the largest symmetric solution of the corresponding algebraic Riccati equation.

\begin{theorem}
\label{thm:sE-algebraic-Riccati-equation-backward}
    Consider the following semidefinite programming problem:
    \begin{align}
    \label{eq:SP-backward-case}
        \begin{cases}
            \max\limits_{S\in\dbS^n}\tr(S)\\
            \text{subject to }-AS-SA^{\top}+CSC^{\top}+BB^{\top}-S^2\geq0.
        \end{cases}
    \end{align}
    Then problem \eqref{eq:SP-backward-case} admits a unique optimal solution $\bar S$.
    Moreover, $\bar S$ is the largest symmetric solution of the algebraic Riccati equation
    \begin{align}
    \label{eq:bacward-case-algebraic-Riccati-equation}
        -AS-SA^{\top}+CSC^{\top}+BB^{\top}-S^2=0
    \end{align}
    and satisfies $\bar S\geq0$ and $\sE=\im\bar S$.
\end{theorem}

\begin{proof}
    Since every feasible solution $S$ of \eqref{eq:SP-backward-case} satisfies
    \begin{align*}
        |S|^2=\tr(S^2)\leq\tr[(C^{\top}C-A-A^{\top})S]+\tr(BB^{\top})\leq|C^{\top}C-A-A^{\top}||S|+|B|^2,
    \end{align*}
    the feasible set is bounded.
     Set
    \begin{align*}
        \cR(S)\triangleq-AS-SA^{\top}+CSC^{\top}+BB^{\top}-S^2.
    \end{align*}
    Choose $\alpha>0$ sufficiently large such that $\cR(\alpha I)<0$ and $S<\alpha I$ for every feasible solution $S$.
    Set $Y_0=\alpha I>0$ and define $Y_{k+1}$ recursively by the Lyapunov equation
    \begin{align}
    \label{eq:backward-Lyapunov}
        F_kY_{k+1}+Y_{k+1}F_k^{\top}=CY_kC^{\top}+BB^{\top}+Y_k^2,
    \end{align}
    where $F_k=A+Y_k$.
    We claim that the sequence $\{Y_k\}_{k\geq0}$ is well-defined and satisfies 
    \begin{align*}
        0<Y_{k+1}\leq Y_k,\quad\cR(Y_k)\leq0,\quad k\geq0.
    \end{align*}
    Indeed, suppose that $Y_k>0$ and $\cR(Y_k)\leq0$.
    Then
    \begin{align*}
        F_kY_k+Y_kF_k^{\top}=CY_kC^{\top}+BB^{\top}+Y_k^2-\cR(Y_k)\geq CY_kC^{\top}+BB^{\top}+Y_k^2>0.
    \end{align*}
    Hence, $-F_k$ is Hurwitz and \eqref{eq:backward-Lyapunov} admits a unique symmetric solution $Y_{k+1}$ satisfying $0<Y_{k+1}\leq Y_k$.
    Moreover, it follows from \eqref{eq:backward-Lyapunov} that 
    \begin{align*}
        \cR(Y_{k+1})=C(Y_{k+1}-Y_k)C^{\top}-(Y_{k+1}-Y_k)^2\leq0.
    \end{align*}
    This proves the claim by induction.
    Consequently, $\bar S\triangleq\lim_{k\to\infty}Y_k\geq0$ exists.
    Letting $k\to\infty$ in \eqref{eq:backward-Lyapunov}, we obtain $\cR(\bar S)=0$.

    Now let $S$ be any feasible solution of \eqref{eq:SP-backward-case}.
    Note that $Y_0>S$ and 
    \begin{align*}
        F_k(Y_{k+1}-S)+(Y_{k+1}-S)F_k^{\top}=C(Y_k-S)C^{\top}+(Y_k-S)^2+\cR(S).
    \end{align*}
    Since $\cR(S)\geq0$, by induction, $Y_k\geq S$ for all $k\geq0$.
    Hence, $\bar S\geq S$.
    Therefore, $\bar S$ is the largest symmetric solution of \eqref{eq:bacward-case-algebraic-Riccati-equation} and the unique optimal solution of \eqref{eq:SP-backward-case}.

    Since $\bar S\geq0$ and $\cR(\bar S)=0$, \autoref{lem:backward-Riccati-maximal-stabilizable-subspace} yields $\im\bar S\subset\sE$.
    It remains to show that $\sE\subset\im\bar S$.
    Note that system \eqref{eq:SDE-backward-t=0} can be written as $[A,0;(B,C),(0,I_n)]$.
    Accordingly, the operator $\cM$ defined by \eqref{eq:cM} becomes
    \begin{align*}
        \cM(K)=
        \begin{pmatrix}
            A^{\top}K+KA&KB&KC\\
            B^{\top}K&0&0\\
            C^{\top}K&0&K
        \end{pmatrix},\quad
        K\in\dbS^n.
    \end{align*}
    Fix any $x\in\sE$.
    By \autoref{lem:cM*-sE}, there exists $Z\in\bar\dbS_+^{2n+m}$ such that $\cM^*(Z)+xx^{\top}=0$.
    For each $k\geq0$, set $K_k=Y_k^{-1}$.
    Since $\cR(Y_k)\leq0$, we have
    \begin{align*}
        A^{\top}K_k+K_kA+I-K_kBB^{\top}K_k-K_kCK_k^{-1}C^{\top}K_k=-K_k\cR(Y_k)K_k\geq0.
    \end{align*}
    Thus, by the Schur complement,
    \begin{align*}
        \cM(K_k)\geq-\diag(I_n,I_m,0)\geq-I.
    \end{align*}
    Hence, 
    \begin{align*}
        x^{\top}K_kx=-\tr[K_k\cM^*Z]=-\tr[\cM(K_k)Z]\leq\tr(Z).
    \end{align*}
    It follows that 
    \begin{align*}
        xx^{\top}\leq(x^{\top}K_kx)K_k^{-1}\leq\tr(Z)Y_k.
    \end{align*}
    Letting $k\to\infty$, we obtain $xx^\top\leq\tr(Z)\bar S$, which implies that $\ker\bar S\subset\ker(xx^{\top})$.
    Hence, $x\in\im\bar S$.
    This completes the proof.
\end{proof}


\end{document}